\documentclass[3p,12pt]{elsarticle}
\biboptions{numbers,sort&compress}

\usepackage[utf8]{inputenc}   
\newif\ifdraftnotes
\draftnotesfalse
\ifdraftnotes
  \usepackage[english, vietnamese]{babel}
\fi

\usepackage{amsmath}
\usepackage{amssymb}
\usepackage{amsthm}
\usepackage{graphicx}
\graphicspath{{fig/}}
\usepackage{tikz}
\usetikzlibrary{arrows.meta,calc}
\usepackage{caption}
\usepackage{bookmark}
\usepackage{microtype}
\hypersetup{%
  pdftitle={Beyond the Relative Convex Hull: Diffraction Arrivals and the Hidden Part of a Crack},
  pdfauthor={Dau The Phiet, Phan Thanh An}}

\newcommand{\C}{\mathcal{C}}

\newcommand{\dA}{d_{\mathcal{A}}}

\newcounter{statement}[section]

\newtheorem{theorem}[statement]{Theorem}
\newtheorem{lemma}[statement]{Lemma}
\newtheorem{proposition}[statement]{Proposition}
\newtheorem{corollary}[statement]{Corollary}
\theoremstyle{definition}
\newtheorem{definition}[statement]{Definition}
\newtheorem{assumption}[statement]{Assumption}
\newtheorem{remark}[statement]{Remark}

\theoremstyle{definition}

\numberwithin{equation}{section}

\usepackage{xcolor}
\IfFileExists{ulem.sty}{\usepackage[normalem]{ulem}}{}
\providecommand{\sout}[1]{#1}

\ifdraftnotes
  \newcommand{\vn}[1]{\foreignlanguage{vietnamese}{#1}}
  \newcommand{\cmt}[1]{{\color{red}\,[\vn{#1}]\,}}
  \newcommand{\del}[1]{{\color{red}\sout{#1}}}
  
\else
  \newcommand{\vn}[1]{#1}
  \newcommand{\cmt}[1]{}
  \newcommand{\del}[1]{}
  
\fi

\makeatletter
\@ifundefined{affiliation}{%
  \newcommand{\affiliation}[2][]{%
    \begingroup
    \def\organization##1{##1}\def\addressline##1{##1}%
    \def\city##1{##1}\def\postcode##1{##1}\def\country##1{##1}%
    \address[#1]{#2}%
    \endgroup}%
}{}
\makeatother

\begin{document}

\begin{frontmatter}

\title{Beyond the Relative Convex Hull: Diffraction Arrivals and the Hidden Part of a Crack}

\author[fas,vnu]{Dau The Phiet\corref{cor1}}
\ead{dauthephiet@hcmut.edu.vn}
\cortext[cor1]{Corresponding author}

\author[imcs,fas,vnu]{Phan Thanh An}

\affiliation[imcs]{organization={Institute of Mathematical and Computational Sciences, Ho Chi Minh City University of Technology (HCMUT)},
            addressline={268 Ly Thuong Kiet, Dien Hong Ward},
            city={Ho Chi Minh City},
            country={Vietnam}}
\affiliation[fas]{organization={Faculty of Applied Science, Ho Chi Minh City University of Technology (HCMUT)},
            addressline={268 Ly Thuong Kiet, Dien Hong Ward},
            city={Ho Chi Minh City},
            country={Vietnam}}
\affiliation[vnu]{organization={Vietnam National University Ho Chi Minh City},
            addressline={Linh Xuan Ward},
            city={Ho Chi Minh City},
            country={Vietnam}}

\begin{abstract}
Boundary measurements of first-arrival geodesic length determine a crack only through its relative convex hull. We show that this obstruction is sharper than non-uniqueness. Between two boundary points the length-minimizing admissible trajectory is itself determined by the relative convex hull, so that every functional of that trajectory is blind to the part of the crack hidden inside the hull: not only the arrival time, but the number of times the trajectory pivots at a tip or a junction, the set along which it slides, and therefore the leading amplitude predicted by the geometric theory of diffraction. Measuring energy rather than time buys nothing as long as only the first arrival is read. We then show that the obstruction is specific to the first arrival. Every tip and junction of the crack acts as a secondary source in the sense of Huygens and contributes a later arrival, smaller by a factor of order $k^{-m/2}$ with $m$ the number of diffracting vertices on the two legs. The resulting arrival spectrum is not determined by the relative convex hull, and we prove that for a polygonal crack it determines the crack completely, vertices and incidences alike, under explicit hypotheses. The vertices seen directly from the boundary are located by trilateration along a single boundary arc. The buried ones, which no trilateration reaches, are located all at once, as the unique rigid placement of the framework whose bars are the measured records; a record is an identity holding at the last pivot between quantities that are themselves measured arrivals, the last pivot being recognized by a drop of exactly one in the pivot count. The invariant that organizes the statement is the visibility depth, the least number of corners a trajectory from the boundary must round to reach a vertex. A numerical experiment on two cracks with the same hull confirms both halves: the first-arrival boundary data agree exactly in double precision and have vanishing derivative with respect to the hidden vertices, while the reconstruction recovers vertices that are invisible in a straight line from the whole boundary.
\end{abstract}


\end{frontmatter}

\section{Introduction}\label{sec:intro}

A crack obstructs propagation without occupying volume.
In \cite{ForwardPaper} the shortest-path problem in a domain $\Omega$ carrying such a barrier $\C$ was cast as a Hamilton--Jacobi variational inequality on the slit completion $\widehat\Omega$, whose unique viscosity solution is the admissible geodesic distance.
The viscosity theory such a formulation rests on is that of optimal control under a state constraint \cite{Soner1986,BardiCapuzzoDolcetta1997}.
That analysis also describes the minimizers: in the plane an optimal trajectory is a concatenation of straight segments, sliding arcs and pivots at tips and junctions, and each lip of the crack splits into an illuminated set, a sliding set, and a free boundary separating them.
A tip acts there as a secondary source, which is the optimality-theoretic counterpart of the launching geometry of the geometric theory of diffraction \cite{Keller1962}.
A companion manuscript poses the inverse problem of reconstructing the crack from boundary measurements of geodesic length, and establishes the obstruction recalled below \cite{InversePaper}.

\paragraph{What is already known.}
Three strands bear directly on what follows.

The amplitude carried by a diffracted ray is governed by a rigorous theory.
On a conic manifold the diffracted, non-direct wave is $(n-1)/2-\varepsilon$ derivatives smoother than the main front under a nonfocusing hypothesis \cite{MelroseWunsch}, and for a diffractive geodesic undergoing $k$ diffractions the corresponding trace amplitude lies in the symbol class $S^{-k(n-1)/2}$ \cite{FordWunsch}, the order dropping by $(n-1)/2$ at each diffraction.
In the plane this is the grading $k^{-m/2}$ by the number $m$ of diffracting corners.
The relevant geometry is that of Euclidean surfaces with conical singularities \cite{Hillairet2005}, and the slit completion of a polygonal crack is exactly such a surface: a tip is a cone point of angle $4\pi$, and a junction splits into one cone point per sector.
We take this grading from the literature and do not reprove it.

Second, that grading has recently been turned into an inverse theory.
For a rigid polygonal obstacle in the plane, a single pulsed point source recorded on a receiver curve determines the \emph{visible} portion of the obstacle: the diffracted arrival times locate the visible vertices and the diffraction coefficients give the orientations and opening angles \cite{BaoChenLuXiong2026a}, with a numerical implementation and experiments on convex and concave corners, polygons and a star-shaped obstacle in \cite{ChenXiongXu2026}, and a three-dimensional counterpart for a single cone in \cite{BaoChenLuXiong2026b}.
Those works are explicit about the limit of the method: only vertices visible from both source and receiver produce a primary diffracted wave, the multiply diffracted waves are weaker and are discarded, and invisible vertices are not determined.
A corner whose exterior angle is $2\pi/N$ is moreover non-diffractive and radiates nothing at all \cite{BaoChenLuXiong2026a}.

Third, in the time-harmonic setting a sound-soft piecewise linear crack is determined by the far field for a single incident wave \cite{CrackOneWave}, under the hypothesis that the crack lies on the boundary of a convex polygon, by arguments of Rellich \cite{Rellich1943} and factorization type rather than by travel times; and sound-soft cracks are determined by the multi-frequency far field at a single fixed incident direction \cite{LiLiu2024}, by low-frequency asymptotics.
Those uniqueness statements are of a different nature from the one below.
They ask for the whole far field over a range of frequencies and return no construction, whereas the data used here is a finite list of arrival times and integers, the crack may carry junctions, and the argument is constructive; what they do not need, and what the construction below does need, is that the vertices be reachable at all.
Recovering a domain from the geometry of the rays it reflects is a classical subject \cite{PetkovStoyanov1992}; what the data below supplies is the diffracted rays rather than the reflected ones.
The convex scattering support of \cite{KusiakSylvester2003} is the scattering analogue of the hull obstruction met below.

\paragraph{What this paper does.}
Concavity is not the obstruction; invisibility is.
The two must be separated, and the invariant that separates them is the \emph{visibility depth} $\delta(V)$, the least number of corners a trajectory from the boundary must round in order to reach $V$.
The theory just described operates where $\delta\equiv0$, and says so.
Everything here concerns $\delta>0$.

We prove two things.
First a rigidity statement: when the interior of the relative convex hull of the crack is a dead end, the minimizing trajectory between two boundary points is determined by that hull alone, so that \emph{every} functional of the first arrival is blind to whatever the hull hides, amplitude included, and the data is stationary in the directions that move the hidden part.
Reading energy instead of time buys nothing as long as only the first arrival is read.
Second an identifiability statement: the full graded arrival spectrum, in which the multiply diffracted arrivals are the signal rather than the noise, determines the crack completely, and determines it by a construction, trilateration for the vertices with $\delta=0$ and, for all the others at once, a single rigid placement of the framework carried by the measured records.
The engine is an identity at the last pivot between quantities that are themselves measured arrivals, together with a criterion recognizing the last pivot from the labels alone.

Two points of contact with \cite{ChenXiongXu2026} are worth naming, since both are places where reading the later arrivals helps.
The separation of the arrival branches meets the limitation those authors record, that the time windows of two arrivals overlap when two vertices lie close together: the branches here are separated as functions of the receiver, by analytic continuation along $\partial\Omega$, and not by windowing a single record.
And the directions of the segments are read off the geometry of the visibility arcs rather than off calibrated diffraction coefficients, which returns every segment at a recovered vertex instead of one shadowed edge adjacent to a visible one.

Section~\ref{sec:setting} fixes the setting, defines the data and collects the standing assumptions.
Section~\ref{sec:blind} proves the rigidity statement.
Section~\ref{sec:spectrum} separates the arrival branches, characterizes the arcs along which a difference of arrivals is constant, identifies the last pivot, and proves identifiability.
Section~\ref{sec:numerics} reports the experiments, among them a reconstruction whose finite and arithmetic steps are checked by machine and a direct test of the arrival grading against a solved wave equation, and Section~\ref{sec:conclusion} concludes.

\section{Setting, data and standing assumptions}\label{sec:setting}

\subsection{The crack and its slit completion}\label{sec:slit}

Throughout, $\Omega\subset\mathbb R^2$ is a bounded open convex polygon and $\C\subset\Omega$ is a \emph{polygonal crack}: a finite union of closed segments, any two of which meet, if at all, only at a common endpoint.
Its \emph{vertices} are the endpoints of those segments, the set of them being written $\C_{\mathrm{sing}}=\{V_1,\dots,V_N\}\subset\Omega$; a vertex lying on exactly one segment is a \emph{tip}, one lying on $k\ge2$ is a \emph{junction} of degree $k$.
Admissible trajectories, the slit completion $\widehat\Omega$ and the admissible path metric $\dA$ are those of \cite{ForwardPaper}; $\dA$ is the length metric of $\widehat\Omega$, and in particular a metric, so the triangle inequality is available.

For $V\in\C_{\mathrm{sing}}$ of degree $k$, the set $(B_r(V)\cap\Omega)\setminus\C$ has, for small $r$, exactly $k$ connected components when $k\ge2$ and one when $k=1$; we call them the \emph{sectors at $V$} and write $\theta(V^\sigma)\in(0,2\pi]$ for the angle of the sector $\sigma$, so that $\sum_\sigma\theta(V^\sigma)=2\pi$, a tip having the single sector of angle $2\pi$.
In $\widehat\Omega$ the vertex $V$ is replaced by the $k$ points $V^\sigma$, one per sector, a tip remaining a single point.
Put
\[
\widehat\C:=\bigl\{V^\sigma:\ V\in\C_{\mathrm{sing}},\ \sigma\text{ a sector at }V\bigr\}\subset\widehat\Omega .
\]
A trajectory reaching $V$ inside $\sigma$ reaches the point $V^\sigma$ and cannot continue into another sector, so $\dA(x,V^\sigma)$ depends on $\sigma$ and the distinction is not cosmetic: at a junction the straight segment from $V$ to a point of another sector may well be unobstructed and still be unreachable.

\begin{remark}\label{rem:cone}
$\widehat\Omega$ is a Euclidean surface with conical singularities in the sense of \cite{Hillairet2005}, the cone points being the elements of $\widehat\C$; doubling across the two faces of the crack turns the sector $V^\sigma$ into a cone of total angle $2\theta(V^\sigma)$, a tip into a cone of angle $4\pi$.
This is the geometry in which the grading recalled in Section~\ref{sec:intro} is proved.
\end{remark}

A sector is \emph{non-diffractive} when it radiates no diffracted wave.
A Euclidean cone is non-diffractive exactly when its total angle is $2\pi/N$ for an integer $N\ge1$, such a cone being a quotient of the plane by a rotation \cite{Hillairet2005}, and by Remark~\ref{rem:cone} the cone attached to $V^\sigma$ has total angle $2\theta(V^\sigma)$.
Hence
\begin{equation}\label{eq:nondiff}
V^\sigma\ \text{is non-diffractive}
\quad\Longleftrightarrow\quad
\theta(V^\sigma)=\pi/N\ \text{ for some integer }N\ge1 ,
\end{equation}
and we write $\widehat\C_{\mathrm{d}}\subset\widehat\C$ for the diffractive points.
Only these produce arrivals, so only these can be seen by any of the data below.
The doubling of Remark~\ref{rem:cone} is the even extension across the two faces of the crack, which is the reflection belonging to the sound-hard condition that Remark~\ref{rem:grazing} below fixes; \eqref{eq:nondiff} is used here only in that setting.

\begin{lemma}\label{lem:onediffractive}
Every tip and every junction of degree two carries a diffractive sector.
A junction of degree $k\ge3$ need not: three segments, two of them collinear and the third perpendicular, give the sectors $\pi,\pi/2,\pi/2$, and four segments meeting at right angles give four sectors of angle $\pi/2$, every one of them non-diffractive in both cases.
\end{lemma}

\begin{proof}
A tip has the single sector $\theta=2\pi$, and a junction of degree two has two sectors $\theta$ and $2\pi-\theta$ with $\theta\in(0,\pi)$, the value $\theta=\pi$ being excluded because the two segments would then be collinear and $V$ would not be a vertex.
In both cases some sector has $\theta(V^\sigma)>\pi$, while $\pi/N\le\pi$ for every $N\ge1$, so that sector fails \eqref{eq:nondiff}.
For the second statement, a junction of degree $k$ all of whose sectors are non-diffractive has angles $\pi/N_1,\dots,\pi/N_k$ summing to $2\pi$, that is $\sum_i 1/N_i=2$ in integers $N_i\ge1$.
For $k=3$ the only solution, up to order, is $(1,2,2)$: were every $N_i$ at least $2$ the sum would be at most $3/2$, so some $N_i$ is $1$, and the other two then satisfy $1/N_2+1/N_3=1$, which forces $N_2=N_3=2$ since $N_2=1$ would leave $1/N_3=0$.
It gives the angles $\pi,\pi/2,\pi/2$, a straight line through $V$ with a perpendicular segment attached.
For $k=4$ the solution $(2,2,2,2)$ is the right-angle cross.
\end{proof}

\begin{remark}\label{rem:pivotdiffractive}
A minimizer never pivots at a sector of angle at most $\pi$, and in particular never at a non-diffractive one.
Let a minimizer reach $V$ inside $\sigma$ and leave inside $\sigma$, and let $u$ and $v$ be the directions of its two legs measured from $V$, both lying in the arc of directions of $\sigma$.
Let $\alpha$ be the angle from $u$ to $v$ measured inside that arc; the way round outside it is blocked by $\C$, so $\alpha\le\theta(V^\sigma)$.
Take $\varepsilon$ smaller than the length of either leg and small enough that $B_\varepsilon(V)$ meets $\C$ only in the segments incident to $V$.
If $\alpha<\pi$ the wedge between $u$ and $v$ is convex and lies in $\sigma$, so replacing the two legs by the chord joining their points at distance $\varepsilon$ from $V$ gives an admissible curve shorter by $2\varepsilon\bigl(1-\sin(\alpha/2)\bigr)>0$, and the trajectory was not minimizing.
Hence $\alpha\ge\pi$; and $\alpha=\pi$ makes $u$ and $v$ opposite, so that the trajectory passes straight through $V$ and $V$ is not a pivot.
A pivot therefore has $\theta(V^\sigma)\ge\alpha>\pi$, while $\pi/N\le\pi$ for every $N\ge1$, so \eqref{eq:nondiff} fails there.
A non-diffractive sector is thus not merely unseen by the data; it is absent from every minimizer as well.
\end{remark}

A vertex of the kind in the second half of Lemma~\ref{lem:onediffractive} is absent from $\widehat\C_{\mathrm{d}}$ altogether and is invisible to the data; it is the one obstruction of this type and it is removed by the genericity of the angles.
For a crack that is a union of arcs, so of vertices of degree at most two, the lemma says that no vertex can hide behind the exceptional angles, and the only points \eqref{eq:nondiff} removes are the inner sectors of angle $\pi/N$, $N\ge2$, at a junction.
The right angle is one of these, so a crack drawn on a grid has a non-diffractive sector at every junction, and the configuration of Section~\ref{sec:numerics} is chosen to keep every angle away from these values.

Condition \eqref{eq:nondiff} is stated for a two-sided crack, where the sector is doubled across the two faces of the slit.
It is not the condition of \cite{BaoChenLuXiong2026a}, which concerns the exterior angle at a corner of a solid obstacle, a geometry with a single sector and no doubling; the two describe different surfaces and are not comparable term by term.

\subsection{Minimizers and the lexicographic selection}\label{sec:minimizers}

\begin{lemma}\label{lem:polyline}
For $x\in\overline\Omega$ and $\hat y\in\widehat\Omega$ the infimum defining $\dA(x,\hat y)$ is attained, and every minimizer is a polyline whose interior vertices lie in $\C_{\mathrm{sing}}$ and are, as points of $\widehat\Omega$, pairwise distinct.
\end{lemma}

\begin{proof}
Existence follows from the Arzel\`a--Ascoli theorem applied to a minimizing sequence parametrized by arclength, the admissibility constraint being closed under uniform convergence.
If a minimizer contained a point of $\overline\Omega\setminus(\C_{\mathrm{sing}}\cup\partial\Omega)$ at which it is not locally a segment, then either that point lies in $\Omega\setminus\C$, where a neighbourhood is free and the curve could be shortened by a chord, or it lies in the relative interior of a segment of $\C$, where the same chord argument applies on the side the curve occupies, the segment being straight.
Finally a minimizer visits no point of $\widehat\Omega$ twice: a closed loop based at a point of $\widehat\Omega$ has positive length and may be excised, the two visits being to the same point of the slit completion, so that the excision leaves an admissible curve.
Hence the pivots are pairwise distinct as points of $\widehat\C$, which is not the same as being distinct as points of the plane: a minimizer may well pivot twice at one vertex of $\C$, in two different sectors.
\end{proof}

By Lemma~\ref{lem:polyline} a minimizer is described by the finite sequence of vertices it pivots at.

\begin{definition}\label{def:index}
For $x\in\overline\Omega$ and $V^\sigma\in\widehat\C$, the \emph{diffraction index} $m(x,V^\sigma)$ is the least number of interior vertices among the minimizers from $x$ to $V^\sigma$.
A minimizer attaining it is called \emph{lexicographically minimal}: it minimizes length first and the number of pivots second.
\end{definition}

The following restriction property is what lets an induction run along a trajectory; it is the reason the index has to be defined on $\widehat\C$ and not on $\C_{\mathrm{sing}}$.

\begin{lemma}\label{lem:restrict}
Let $\gamma$ be lexicographically minimal from $x$ to $V^\sigma$, let $P$ be one of its pivots and let $\tau$ be the sector of $P$ that $\gamma$ occupies on arrival at $P$.
Then the portion of $\gamma$ from $x$ to $P$ is lexicographically minimal from $x$ to $P^\tau$, the portion from $P$ to $V$ is lexicographically minimal from $P^\tau$ to $V^\sigma$, and
\[
\dA(x,V^\sigma)=\dA(x,P^\tau)+\dA(P^\tau,V^\sigma).
\]
\end{lemma}

\begin{proof}
The portion is length-minimal, since a shorter admissible curve from $x$ to $P^\tau$ concatenated with the unchanged remainder would be admissible, the concatenation taking place inside $\tau$, and shorter.
Suppose it were not pivot-minimal among length-minimal curves from $x$ to $P^\tau$.
Replacing it by one with fewer pivots, again admissible in concatenation because the arrival sector $\tau$ is unchanged, produces a curve from $x$ to $V^\sigma$ of the same length and fewer pivots, contradicting the lexicographic minimality of $\gamma$.
The same argument applied to the remainder shows that it is lexicographically minimal from $P^\tau$ to $V^\sigma$.
The displayed identity is additivity of length along the concatenation.
\end{proof}

\begin{remark}\label{rem:sectorneeded}
Lemma~\ref{lem:restrict} fails if $P^\tau$ is replaced by $P$.
A length-minimal curve from $x$ to $P$ arriving in a sector other than $\tau$ may have fewer pivots and yet admit no continuation to $V^\sigma$, the continuation being blocked at $P$.
Every statement below that compares the index of a vertex with the index of one of its pivots is therefore to be read on $\widehat\C$.
\end{remark}

\subsection{Piecewise analyticity along the boundary}\label{sec:analytic}

Fix once and for all an arclength parametrization of $\partial\Omega$ and identify $\partial\Omega$ with the circle $\mathbb R/\ell\mathbb Z$.

\begin{lemma}\label{lem:pwanalytic}
For each $V^\sigma\in\widehat\C$ there is a finite set $F(V^\sigma)\subset\partial\Omega$ such that on each component of $\partial\Omega\setminus F(V^\sigma)$ the function $\dA(\cdot,V^\sigma)$ is real-analytic of the form $|x-Q|+c$, with $Q\in\C_{\mathrm{sing}}$ the first pivot, or $|x-V|$, and the index $m(\cdot,V^\sigma)$ is constant.
Moreover $\dA(\cdot,V^\sigma)$ is $1$-Lipschitz on $\partial\Omega$ for the arclength distance.
\end{lemma}

\begin{proof}
By Lemma~\ref{lem:polyline} the pivots of a minimizer are pairwise distinct points of $\widehat\C$, so there are finitely many possible pivot sequences.
For a fixed sequence $s$ the set of $x\in\partial\Omega$ for which the associated polyline is admissible is cut out by finitely many conditions of the form ``the segment $[x,Q]$ does not cross the segment $[a,b]$'', each of which excludes from a side of $\partial\Omega$ the trace of a wedge with apex $Q$, hence a finite union of intervals; the conditions at the pivots do not involve $x$ except through the first leg and are treated in the same way.
On the set where $s$ is admissible the length $L_s(x)=|x-Q_s|+c_s$ is real-analytic.
Now $\dA(\cdot,V^\sigma)$ is the pointwise minimum of the finitely many $L_s$ over the sets where they are defined.
Two distinct real-analytic functions on an interval agree on a discrete set, so on each side of $\partial\Omega$ the minimum switches at finitely many points; adding the finitely many endpoints of the admissibility intervals and the corners of $\partial\Omega$ gives $F(V^\sigma)$.
On a component of the complement the set of sequences realizing the minimum is constant, and two of the $L_s$ that agree on an interval are equal as functions, hence share their first pivot and their remaining length.
This gives the stated form, and $m(\cdot,V^\sigma)$, the least pivot count among the minimizing sequences, is constant there.
For the Lipschitz bound, $\C\subset\Omega$ and $\Omega$ is open, so $\partial\Omega$ is disjoint from $\C$ and the boundary arc joining two points of $\partial\Omega$ is admissible; hence $\dA$ of two boundary points is at most their arclength distance, and the triangle inequality for $\dA$ gives the bound.
The chord between them would not serve, since it may cross $\C$.
\end{proof}

We write $F:=\bigcup_{V^\sigma\in\widehat\C}F(V^\sigma)$, a finite set, and call the components of $\partial\Omega\setminus F$ the \emph{regular arcs}.
On a regular arc every arrival is analytic and every index is constant.

\subsection{The data}\label{sec:data}

\begin{definition}\label{def:data}
The \emph{graded arrival data} is the family
\begin{equation}\label{eq:data}
\mathcal D(x):=\Bigl\{\bigl(\dA(x,V^\sigma),\ m(x,V^\sigma)\bigr)\ :\ V^\sigma\in\widehat\C_{\mathrm{d}}\Bigr\},
\qquad x\in\partial\Omega,
\end{equation}
regarded as an unordered family of pairs, with multiplicity and without any labelling by the vertex producing it.
\end{definition}

Two comments on what \eqref{eq:data} idealizes.
The travel times are the arrival times of the diffracted wavefronts emitted by the cone points of $\widehat\Omega$; this is the measurement modelled and implemented in \cite{BaoChenLuXiong2026a, ChenXiongXu2026}, and it is also what time-of-flight diffraction reads in non-destructive testing, where a defect is sized from the signals diffracted at its tips rather than from the specular reflection; there the arrivals of \emph{primary} diffraction are isolated and the later ones discarded, whereas here the whole family is retained and the later arrivals are the signal.
The integer $m$ is the order of the arrival in the grading of \cite{FordWunsch}, so reading it amounts to reading the power of the frequency at which an arrival appears; this is the only role the amplitudes play, and no amplitude is used quantitatively.

The monostatic data \eqref{eq:data} is read off the bistatic spectrum by letting the receiver tend to the source, and that is the direction we use.
Passing the other way requires knowing which arrival at $x$ and which at $y$ come from the same point of $\widehat\C$, that is, it already requires the separation carried out in Section~\ref{sec:branches}.

Since $\partial\Omega$ is connected and disjoint from $\C$, a point of $\widehat\C$ reachable from one boundary point is reachable from all of them, so $\mathcal D(x)$ has the same number of entries for every $x$; points of $\widehat\C$ reachable from nowhere are invisible to the data and are excluded by Assumption~\ref{ass:anchors} below.

\subsection{Standing assumptions}\label{sec:standing}

All of the following are conditions on the crack alone.
The first two are generic, in the sense that their failure confines the vertex positions to a closed set of positive codimension, and they are what makes the data readable.
The third is not a genericity condition but a condition on the shape of the hull, and enters only in Section~\ref{sec:blind}.

\begin{assumption}\label{ass:collinear}
No three vertices of $\C_{\mathrm{sing}}$ are collinear.
\end{assumption}

\begin{assumption}\label{ass:separate}
No two of the functions $\dA(\cdot,V^\sigma)$, $V^\sigma\in\widehat\C_{\mathrm{d}}$, agree on a nonempty open subset of $\partial\Omega$, and no two of them take a common value at a point of the finite set $F$ of Lemma~\ref{lem:pwanalytic}.
\end{assumption}

\begin{assumption}\label{ass:pocketstanding}
Every connected component of $\operatorname{int}H\setminus\C$ meets at most one free chord of $\partial H$, where $H$ is the relative convex hull of $\C$ in $\Omega$.
\end{assumption}

By Lemma~\ref{lem:pwanalytic} the first half of Assumption~\ref{ass:separate} makes the set on which two of the functions coincide finite, two distinct real-analytic functions on a regular arc agreeing only on a discrete set.
The assumption is what makes the separation of the arrival branches unambiguous: two branches may cross, and at a crossing the matching by value alone is undetermined, but a crossing interior to a regular arc is resolved by analytic continuation.
What has to be excluded is a crossing sitting exactly at a point where one of the branches ceases to be analytic.
Assumption~\ref{ass:pocketstanding} is used only in Section~\ref{sec:blind}; it is discussed there and is not a genericity condition but a condition on the shape of the hull.

The remaining assumptions concern the reconstruction and are stated where they are used: Assumption~\ref{ass:anchors} on reachability, Assumption~\ref{ass:arcs} on the class of cracks, Assumption~\ref{ass:rigid} on the rigidity of the framework of branches, and Assumption~\ref{ass:exposed} on exposed edge directions.

\subsection{The grading}\label{sec:grading}

The index $m$ enters the data as a label and nothing more, but it is worth recording why the label exists.
Along a trajectory with $m$ diffracting corners and sliding set $\Sigma$, geometrical optics predicts
\begin{equation}\label{eq:order}
a\ \asymp\ k^{-m/2}\exp\Bigl(-c\,k^{1/3}\!\int_\Sigma\kappa^{2/3}\,ds\Bigr),
\end{equation}
and the first factor is rigorous: on a conic manifold each diffraction costs $(n-1)/2$ derivatives \cite{MelroseWunsch}, and for $k$ diffractions the corresponding amplitude lies in $S^{-k(n-1)/2}$ \cite{FordWunsch}, which in the plane is $k^{-m/2}$.
By Remark~\ref{rem:cone} the surface $\widehat\Omega$ is of the required type.
No use is made of \eqref{eq:order} beyond the statement that the integer $m$ is readable from the data.

\begin{remark}\label{rem:grazing}
The exponential factor in \eqref{eq:order} is absent for a polygonal crack, every sliding arc being straight, but the sliding legs themselves need a word, because the reconstruction of Section~\ref{sec:spectrum} rests on them.
A trajectory whose leg from $P$ to $V$ runs along a segment of $\C$ arrives at $V$ along the crack, that is at grazing incidence, and whether the diffraction there carries the order of \eqref{eq:order} depends on the condition the crack imposes.
On a sound-soft crack the field vanishes on the crack, so the field reaching $V$ along it vanishes too and the arrival is suppressed; Section~\ref{sec:numwave} measures it below $10^{-4}$ of a non-grazing arrival at the same frequency, where \eqref{eq:order} would put it at $k^{-1/2}$ of it.
On a sound-hard crack the field on the crack does not vanish and the grazing arrival survives.
The distinction is not a detail: on the spiral of Section~\ref{sec:numerics} the minimizer reaching a buried point of $\widehat\C$ has its final leg along a segment of $\C$ at every one of the $960$ boundary samples, and the two records that place the buried vertices are of exactly that kind.
We therefore take $\C$ to be sound-hard throughout, which is also the usual model of a traction-free crack.
\end{remark}

\begin{remark}\label{rem:huygens}
The dynamic programming principle of \cite{ForwardPaper} is the geometric form of the principle of Huygens: writing $S_s=\{\dA(x^*,\cdot)=s\}$,
\[
\{\dA(x^*,\cdot)\le t\}=\bigcup_{y\in S_s}\overline B_{\dA}(y,t-s),\qquad 0\le s\le t,
\]
each point of a wavefront acting as a secondary source emitting balls of the metric $\dA$ rather than Euclidean balls.
The envelope form of the construction, in which the new front is the envelope of the secondary spheres, is valid only where the value function is differentiable.
It fails on the cut locus, where the first arrival is the smaller of two competing values, and at the points of $\widehat\C$, where the set of admissible arrival directions degenerates.
Those failures are not defects of the construction but the source of the secondary emission: a tip radiates into the full circle and a junction into the sector it was reached from, which is the emission the data \eqref{eq:data} records.
\end{remark}

\section{First-arrival observables are blind to the hull}\label{sec:blind}

Write $H=\operatorname{rch}_\Omega(\C)$ for the relative convex hull of $\C$ in $\Omega$; since $\Omega$ is convex and $\C\subset\Omega$, this is the ordinary convex hull of $\C$.
Its boundary consists of parts of $\C$ together with finitely many \emph{free chords}, the maximal open segments of $\partial H$ disjoint from $\C$.
The decomposition is exhaustive: a point of $\partial H$ not lying in $\C$ is not an extreme point of $H$, so it lies in the relative interior of a maximal segment of $\partial H$, and the maximal subsegment around it that misses $\C$ is a free chord.
Hence
\begin{equation}\label{eq:hullpart}
\partial H\setminus\textstyle\bigcup\{\text{free chords}\}\ \subset\ \C,
\qquad\text{so}\qquad
\C\setminus\operatorname{int}H=\partial H\setminus\textstyle\bigcup\{\text{free chords}\},
\end{equation}
the second identity because $\C\subset H$ and $\C$ misses every free chord.
In particular the part of a crack lying outside the interior of its hull is determined by the hull alone.

The obstruction is not a consequence of relative convexity alone.
If $\C$ is a pair of well separated segments, then $H$ is a quadrilateral whose interior is crossed by minimizing trajectories between boundary points, and anything placed between the two segments is seen by the data.
What is needed is that the interior of the hull be a dead end, which is Assumption~\ref{ass:pocketstanding}.

\begin{lemma}\label{lem:deadend}
Under Assumption~\ref{ass:pocketstanding}, no minimizing admissible trajectory between two points of $\overline\Omega\setminus\operatorname{int}H$ meets $\operatorname{int}H$.
\end{lemma}

\begin{proof}
Let $\gamma$ be such a trajectory and suppose it meets $\operatorname{int}H$.
By Lemma~\ref{lem:polyline} it is a polyline, so it meets $\operatorname{int}H$ in finitely many maximal subarcs; let $\gamma'$ be one of them, with endpoints $a$ and $b$.
The boundary $\partial H$ is the union of its free chords with $\partial H\cap\C$, and $\gamma$ cannot cross $\C$, so both $a$ and $b$ lie on free chords, endpoints included.

We claim $\gamma'$ lies in the closure of a single connected component of $\operatorname{int}H\setminus\C$.
Indeed $\gamma'$ is connected and crosses $\C$ nowhere.
It may touch $\C$, and it may round a tip, the punctured neighbourhood of a tip minus $\C$ being connected; but near a point interior to a segment it stays on one side, and near a junction it stays in one sector.
The pieces of $\gamma'$ lying off $\C$ are therefore joined to one another through those contacts and lie in one component of $\operatorname{int}H\setminus\C$, whose closure contains $\gamma'$.
Hence $a$ and $b$ lie on free chords meeting one and the same component, and by Assumption~\ref{ass:pocketstanding} on one and the same free chord $\chi$.

The segment $[a,b]$ is then contained in $\chi$, which is disjoint from $\C$, so replacing $\gamma'$ by $[a,b]$ gives an admissible trajectory with the same endpoints and length at most that of $\gamma$.
Equality would force $\gamma'=[a,b]\subset\chi\subset\partial H$, which does not meet $\operatorname{int}H$ and so contradicts the choice of $\gamma'$.
The inequality is therefore strict and $\gamma$ was not minimizing.
\end{proof}

\begin{theorem}\label{thm:blind}
Let $\C_1,\C_2\subset\Omega$ be polygonal cracks with the same relative convex hull $H$, each satisfying Assumption~\ref{ass:pocketstanding}.
Then for all $x,y\in\partial\Omega$ the minimizing admissible trajectories from $x$ to $y$ for $\C_1$ and for $\C_2$ coincide.
\end{theorem}

\begin{proof}
By \eqref{eq:hullpart} the two cracks agree outside $\operatorname{int}H$, both being equal there to $\partial H$ minus its free chords.
By Lemma~\ref{lem:deadend} a minimizing trajectory between boundary points avoids $\operatorname{int}H$ for either crack, and on $\overline\Omega\setminus\operatorname{int}H$ the two cracks impose the same constraint.
A curve avoiding $\operatorname{int}H$ is therefore admissible for $\C_1$ if and only if it is admissible for $\C_2$, and the two minimization problems coincide.
\end{proof}

\begin{corollary}\label{cor:blind}
Under the hypotheses of Theorem~\ref{thm:blind}, every functional of the first-arrival trajectory agrees for $\C_1$ and $\C_2$ on boundary pairs: the geodesic lengths $L(x,y)$, the number of pivots of the minimizer, the sliding sets and the curvature integrals $\int_\Sigma\kappa^{2/3}$, which vanish for a polygonal crack and are what the statement would control for a curved one, and hence the leading amplitude \eqref{eq:order}.
\end{corollary}

\begin{corollary}\label{cor:derivative}
Let $(\C_t)$ be a family of polygonal cracks satisfying the hypotheses of Theorem~\ref{thm:blind} for a fixed $H$, whose variation is supported in $\operatorname{int}H$.
Then $\partial_t L(x,y)=0$ for all $x,y\in\partial\Omega$.
\end{corollary}

Every $\C_t$ has relative convex hull $H$, so Theorem~\ref{thm:blind} applies to each pair and $L(x,y)$ does not depend on $t$.

Corollary~\ref{cor:derivative} is the quantitative form of the obstruction.
The hidden part of the crack is not merely undetermined by the data; it is a direction in which the data is stationary, so that no choice of regularization or of penalty recovers it from first arrivals.
Section~\ref{sec:numerics} confirms this numerically, the computed derivative being exactly zero in double precision.

\section{Reconstruction from the graded arrivals}\label{sec:spectrum}

For $x,y\in\partial\Omega$ the \emph{diffraction arrival spectrum} is the finite set
\begin{equation}\label{eq:spectrum}
\mathcal S(x,y):=\bigl\{(t_{V^\sigma},\,m_{V^\sigma}):V^\sigma\in\widehat\C_{\mathrm{d}}\bigr\},\qquad
t_{V^\sigma}:=\dA(x,V^\sigma)+\dA(V^\sigma,y),
\end{equation}
with $m_{V^\sigma}:=m(x,V^\sigma)+m(V^\sigma,y)+1$ counting the diffracting corners on the two legs, $V^\sigma$ included.
Letting $y\to x$ returns the monostatic data \eqref{eq:data}, which is what we use.

\begin{proposition}\label{prop:notblind}
The spectrum is not determined by the relative convex hull: there are polygonal cracks $\C_A,\C_B$ satisfying the hypotheses of Theorem~\ref{thm:blind} for a common hull $H$, hence with identical first-arrival boundary data, whose spectra differ at every receiver pair.
\end{proposition}

\begin{proof}
Take the configuration of Section~\ref{sec:numerics}, in which $\C_B$ is obtained from $\C_A$ by prolonging it with two segments, both the added junction and the new free endpoint lying in $\operatorname{int}H$.
Every sector of either crack is diffractive there, so $\widehat\C_{\mathrm{d}}$ has six points for $\C_A$ and ten for $\C_B$: the prolongation turns a tip into a junction and adds a junction and a tip of its own.
Both cracks are single arcs, and a simple arc does not separate the plane, so every one of those points is reachable and contributes an entry to $\mathcal S(x,y)$ for every $x,y$.
The two spectra therefore have different cardinalities at every receiver pair.
\end{proof}
\subsection{Separation of the arrival branches}\label{sec:branches}

The data \eqref{eq:data} is unordered: at each $x$ one reads $\#\widehat\C_{\mathrm{d}}$ pairs but not which point of $\widehat\C_{\mathrm{d}}$ produced which.
Undoing this is the first step, and it is where Assumption~\ref{ass:separate} is spent.

\begin{lemma}\label{lem:branches}
Under Assumption~\ref{ass:separate} the family $\{\mathcal D(x)\}_{x\in\partial\Omega}$ determines the unordered family
\[
\bigl\{\bigl(\dA(\cdot,V^\sigma),\,m(\cdot,V^\sigma)\bigr)\bigr\}_{V^\sigma\in\widehat\C_{\mathrm{d}}}
\]
of pairs of functions on $\partial\Omega$.
\end{lemma}

\begin{proof}
Let $J$ be a regular arc.
By Lemma~\ref{lem:pwanalytic} each $\dA(\cdot,V^\sigma)$ is real-analytic on $J$, so the monic polynomial
\[
\Pi(T,x)=\prod_{V^\sigma\in\widehat\C_{\mathrm{d}}}\bigl(T-\dA(x,V^\sigma)\bigr)
\]
has coefficients which are elementary symmetric functions of the measured values, hence determined by the data, and real-analytic on $J$.
An analytic parametrization of its roots on $J$ exists, namely the family $\dA(\cdot,V^\sigma)$ itself, so no perturbation theorem is required and only uniqueness has to be argued.
Let $\{g_1,\dots,g_M\}$ be real-analytic on $J$ with the same multiset of values as $\{\dA(\cdot,V^\sigma)\}$ at every point.
Fixing $j$, each $x\in J$ satisfies $g_j(x)=\dA(x,V^\sigma)$ for at least one index, and the index set is finite, so one of the coincidence sets has an accumulation point in $J$; by the identity theorem $g_j$ equals that $\dA(\cdot,V^\sigma)$ on all of $J$.
The two families therefore coincide, and the parametrization is unique up to a permutation constant on $J$.
The unordered family of functions is therefore determined on $J$.
The label of a root is read at any point of $J$ at which no two of the values coincide, such points being all but finitely many by Assumption~\ref{ass:separate}, and it is the label of the whole branch on $J$, the index being constant there by Lemma~\ref{lem:pwanalytic}.

It remains to match the branches across a point $p\in F$.
Each $\dA(\cdot,V^\sigma)$ is continuous on $\partial\Omega$ by Lemma~\ref{lem:pwanalytic}, so the one-sided limits at $p$ of the branches on the two adjacent arcs must agree after a permutation.
By Assumption~\ref{ass:separate} no two of the functions take a common value at $p$, so those limits are pairwise distinct and the permutation is unique.
\end{proof}

\begin{remark}\label{rem:crossing}
Two branches may cross, and at a crossing the matching by value is ambiguous.
Interior to a regular arc the ambiguity is removed by analytic continuation; Assumption~\ref{ass:separate} removes the remaining case, a crossing sitting exactly at a point where a branch ceases to be analytic.
A numerical tracker working from samples has neither device and can swap two branches at a crossing, which is a sampling artifact and not an obstruction; Section~\ref{sec:numerics} reports how it is detected and repaired.
The same difficulty is recorded in \cite{ChenXiongXu2026} as the overlapping of arrival-time windows for vertices lying close together.
\end{remark}

\begin{remark}\label{rem:continuum}
The separation is the one step that uses the data as a function on $\partial\Omega$ rather than as a finite list, the continuation across a crossing needing the arrivals on open arcs.
Everything after it consumes finitely many numbers: the trilateration, the records, the placement and the exhaustion all read off a finite set of lengths and indices, which is why the experiments of Section~\ref{sec:numerics} run on $960$ samples.
\end{remark}

\subsection{Arcs of constancy and the last pivot}\label{sec:lastpivot}

The reconstruction rests on the identity
\begin{equation}\label{eq:anchor}
\dA(x,V^\varsigma)=\dA(x,P^\tau)+|P-V|,
\end{equation}
valid when $P$ is the \emph{last} vertex at which a minimizer from $x$ to $V^\varsigma$ pivots and $\tau$ is the sector it occupies there, the final leg being then a single segment.
Both terms on the right are arrivals of \eqref{eq:data}, so \eqref{eq:anchor} relates measured quantities and places $V$ on a circle of measured centre and measured radius.
What has to be settled is when a difference of two arrivals is constant, and how the last pivot is told from the other vertices producing such a constant.
For $V^\varsigma,P^\tau\in\widehat\C_{\mathrm{d}}$ write
\[
\varphi(x):=\dA(x,V^\varsigma)-\dA(x,P^\tau),\qquad x\in\partial\Omega .
\]

\begin{lemma}\label{lem:constancy}
Let $I$ be an arc with nonempty interior contained in a regular arc, and suppose $\varphi$ is constant on $I$.
Then the minimizers from $x$ to $V^\varsigma$ and from $x$ to $P^\tau$ have the same first pivot for $x\in I$, a point of $\widehat\C$ reached directly from $x$ counting as its own first pivot.
\end{lemma}

\begin{proof}
By Lemma~\ref{lem:pwanalytic} the two arrivals are $|x-Q_V|+a$ and $|x-Q_P|+b$ on $I$, with $Q_V,Q_P$ and $a,b$ constant there, so $|x-Q_V|-|x-Q_P|$ is constant on $I$.
If $Q_V\ne Q_P$ the locus where that difference takes a prescribed value is a branch of a hyperbola with foci $Q_V,Q_P$, degenerating to a ray for the value $\pm|Q_V-Q_P|$.
A line meets such a branch in at most two points and $\partial\Omega$ is a finite union of segments, so $I$ would be finite.
In the degenerate case the locus is a ray of the line through $Q_V$ and $Q_P$, and it could contain a subinterval of a side of $\partial\Omega$ only if that side lay on that line; this cannot happen, the line carrying a side of the convex polygon $\Omega$ being disjoint from $\Omega$ while $Q_V,Q_P\in\Omega$.
Hence $Q_V=Q_P$.
\end{proof}

\begin{corollary}\label{cor:trichotomy}
Under the hypotheses of Lemma~\ref{lem:constancy}, one of the following holds on $I$: $P$ is a pivot of the minimizer to $V^\varsigma$, entered in the sector $\tau$; $V$ is a pivot of the minimizer to $P^\tau$, entered in $\varsigma$; or the two minimizers share a first pivot distinct from both and separate at a later vertex.
\end{corollary}

By Lemma~\ref{lem:constancy} the two minimizers share their first pivot, and the three alternatives are the cases where that common pivot is $P^\tau$, where it is $V^\varsigma$, and where it is neither.

Only the first alternative yields a usable relation, and even then the constant is in general not the one \eqref{eq:anchor} requires.

\begin{proposition}\label{prop:lastpivot}
Let $I$ be as in Lemma~\ref{lem:constancy} and suppose that for $x\in I$ the vertex $P$ is a pivot of the minimizer from $x$ to $V^\varsigma$, entered in the sector $\tau$.
Then
\begin{equation}\label{eq:constis}
\varphi\equiv \dA(P^\tau,V^\varsigma)\quad\text{on }I,
\end{equation}
and the following are equivalent.
\begin{enumerate}
\item[(i)] $P$ is the last pivot of that minimizer, for every $x\in I$.
\item[(ii)] $m(x,V^\varsigma)=m(x,P^\tau)+1$ for every $x\in I$.
\item[(iii)] The portion of the minimizer from $P$ to $V$ is the segment $PV$, and then $\varphi\equiv|P-V|$.
\end{enumerate}
\end{proposition}

\begin{proof}
Identity \eqref{eq:constis} is the displayed identity of Lemma~\ref{lem:restrict}.
That (i) implies (iii) is immediate, the final leg carrying no interior vertex, and (iii) implies (i) by definition.
For (i) and (ii), Lemma~\ref{lem:restrict} says that the portion from $x$ to $P$ is lexicographically minimal from $x$ to $P^\tau$, so its pivot count is $m(x,P^\tau)$, and the pivot counts add along the concatenation at $P$:
\[
m(x,V^\varsigma)=m(x,P^\tau)+1+\#\{\text{pivots strictly between }P\text{ and }V\}.
\]
Hence (ii) holds precisely when that count vanishes.
\end{proof}

Of the three conditions only (ii) is a condition on the data, involving nothing but the labels of two arrivals.
Condition (iii) is the one the reconstruction needs, since it turns an anchor into a circle through the unknown $V$.
Proposition~\ref{prop:lastpivot} is what legitimates passing from one to the other, and it is also what fails for an earlier pivot: by \eqref{eq:constis} the constant is then $\dA(P^\tau,V^\varsigma)$, the length of a broken path, which exceeds $|P-V|$, so the circle it defines misses $V$.

Two degeneracies remain, and both are already excluded.
If a broken minimizer from $P$ to $V$ had all its pivots on the segment $PV$ its length would be $|P-V|$ and (iii) would no longer force (i); Assumption~\ref{ass:collinear} forbids this.
And by Corollary~\ref{cor:trichotomy} a pair sharing a first pivot may satisfy (ii) without $P$ being a pivot at all, in which case the constant bears no relation to $|P-V|$; such records are called spurious below, and Assumption~\ref{ass:rigid} is what keeps them from supporting a second placement.

\subsection{Identifiability}\label{sec:identif}

Define the \emph{visibility depth}
\[
\delta(V^\sigma):=\min_{x\in\partial\Omega}m(x,V^\sigma)\in\mathbb N\cup\{\infty\},
\]
and write $\widehat\C_j:=\{V^\sigma\in\widehat\C_{\mathrm{d}}:\delta(V^\sigma)=j\}$.
A point of $\widehat\C_0$ is seen from somewhere on the boundary along a straight segment; a point of $\widehat\C_j$ with $j\ge1$ is seen from nowhere without rounding at least $j$ corners.
The inverse theory of \cite{BaoChenLuXiong2026a, ChenXiongXu2026} operates exactly on $\widehat\C_0$.

\begin{assumption}\label{ass:anchors}
Every point of $\widehat\C_{\mathrm{d}}$ has finite visibility depth, that is, is reachable from the boundary.
\end{assumption}

\begin{remark}\label{rem:anchorsfree}
In the class of Assumption~\ref{ass:arcs} this is automatic.
A finite disjoint union of simple arcs does not separate the plane, having the Alexander dual of a finite set of points, so $\Omega\setminus\C$ is connected and every sector is joined to $\partial\Omega$ by an admissible path.
We state it separately because it is the property the data needs and because a crack carrying a cycle, which Assumption~\ref{ass:arcs} excludes, can seal a pocket and leave a sector unreachable.
\end{remark}

Write $\mathcal V:=\{V:V^\sigma\in\widehat\C_{\mathrm{d}}\text{ for some }\sigma\}$ for the vertices the data can see.

We first record what a branch of positive depth carries, because it decides the shape of everything that follows.

\begin{lemma}\label{lem:carries}
Let $V^\sigma\in\widehat\C_{\mathrm{d}}$ and let $I$ be a regular arc of $\partial\Omega$ in the sense of Lemma~\ref{lem:pwanalytic}.
If $\delta(V^\sigma)\ge1$ then there is a point $P^\tau\in\widehat\C_{\mathrm{d}}$, the same for all of $I$, with
\begin{equation}\label{eq:carries}
\dA(\cdot,V^\sigma)=\dA(\cdot,P^\tau)+|P-V| \qquad\text{on } I .
\end{equation}
\end{lemma}

\begin{proof}
By Lemma~\ref{lem:pwanalytic} the combinatorial type of the minimizer is constant on $I$, so its pivot chain, and in particular its last pivot $P^\tau$, is the same at every point of $I$; the chain is nonempty because $m(\cdot,V^\sigma)\ge\delta(V^\sigma)\ge1$ there, and $P^\tau$ lies in $\widehat\C_{\mathrm{d}}$ by Remark~\ref{rem:pivotdiffractive}.
Proposition~\ref{prop:lastpivot} applied on $I$ gives (iii), that the final leg is the segment from $P$ to $V$, and \eqref{eq:carries} is that statement written out.
\end{proof}

Thus a branch of positive depth is the branch of its last pivot shifted by a constant, and the only thing it says about its own vertex is the number $|P-V|$, one such number for each regular arc.
Nothing in it refers to $V$ in any other way, and in particular nothing in the data of one branch, or of two branches, says that they belong to one and the same vertex.
That is not a defect of the argument below but a property of the measurement, and it is why the unknown of the reconstruction is a map defined on branches and not on vertices.

What is not lost is the number of vertices, provided the class of cracks is fixed in advance.

\begin{assumption}\label{ass:arcs}
$\C$ is a union of $c$ pairwise disjoint polygonal arcs, with $c$ known, and no sector of $\widehat\C$ is non-diffractive.
\end{assumption}

\begin{lemma}\label{lem:count}
Under Assumption~\ref{ass:arcs} the data determines $N:=\#\mathcal V$, namely
\[
N=\tfrac12\bigl(\#\widehat\C_{\mathrm{d}}\bigr)+c .
\]
\end{lemma}

\begin{proof}
A vertex of $\C$ is an endpoint of one or of two of its segments, so it is a tip or a junction of degree two, and the $c$ arcs have $2c$ tips and $N-2c$ junctions.
A tip carries one sector and a junction of degree two carries two, by the description of the sectors in Section~\ref{sec:slit}, so $\#\widehat\C=2c+2(N-2c)=2N-2c$, and $\widehat\C_{\mathrm{d}}=\widehat\C$ by hypothesis.
The data determines $\#\widehat\C_{\mathrm{d}}$, being the number of entries of $\mathcal D(x)$ for any one $x$, which is independent of $x$ as noted after Definition~\ref{def:data}.
\end{proof}

By \eqref{eq:nondiff} the second half of Assumption~\ref{ass:arcs} excludes the angles $\pi/N$ at a junction, which is the genericity already imposed on the configurations of Section~\ref{sec:numerics}; by Lemma~\ref{lem:onediffractive} it is no restriction at a tip.

\begin{definition}\label{def:records}
An \emph{anchor record} is a triple $(\{V^\sigma,P^\tau\},c)$ of two distinct points of $\widehat\C_{\mathrm{d}}$ and a number, for which there is an arc $I\subset\partial\Omega$ with nonempty interior such that, on $I$,
\[
\dA(\cdot,V^\sigma)-\dA(\cdot,P^\tau)\equiv c
\qquad\text{and}\qquad
m(\cdot,V^\sigma)=m(\cdot,P^\tau)+1 .
\]
We write $\mathcal R$ for the set of anchor records.
\end{definition}

Both conditions are conditions on the separated branches, so $\mathcal R$ is determined by the data; this is the point of attaching a record to a pair of branches rather than to a pair of vertices.
By Proposition~\ref{prop:lastpivot}, a record for which $P$ is a pivot of the minimizer to $V^\varsigma$ on $I$ has $P$ as the \emph{last} pivot and
\begin{equation}\label{eq:recordlen}
c=|P-V| .
\end{equation}
Corollary~\ref{cor:trichotomy} leaves two further alternatives, and the label condition disposes of one of them.
Were $V$ a pivot of the minimizer to $P^\tau$ on $I$, Lemma~\ref{lem:restrict} would give $m(\cdot,P^\tau)=m(\cdot,V^\varsigma)+1+m(V^\varsigma,P^\tau)\ge m(\cdot,V^\varsigma)+1$ there, which is incompatible with $m(\cdot,V^\varsigma)=m(\cdot,P^\tau)+1$.
The records that remain come from pairs sharing a first pivot, and for those $c$ bears no relation to $|P-V|$; we call them \emph{spurious}.
Nothing in the data distinguishes the two kinds, and in the configuration of Section~\ref{sec:numerics} half of the records are spurious.

Two features of Definition~\ref{def:records} matter and were absent from the scheme this section replaces.
First the relation is \emph{unordered}: a record constrains a distance and says nothing about which of the two was the target.
Second a record may join two branches of which \emph{neither} is seen directly from the boundary.
Both are indispensable, and Section~\ref{sec:numerics} exhibits a crack on which the reconstruction succeeds only because of them.

Write $\widehat\C_0$ for the branches of depth $0$; the first step of the proof below places each of them, and we write $\mathcal P\subset\mathcal V$ for the set of positions obtained, which is a subset of $\mathcal V$ but can be a proper one.
A \emph{placement} is a map $p:\widehat\C_{\mathrm{d}}\to\overline\Omega$ agreeing with those positions on $\widehat\C_0$ and with $\#p(\widehat\C_{\mathrm{d}})\le N$; it \emph{realizes} the record $(\{V^\sigma,P^\tau\},c)$ when $|p(V^\sigma)-p(P^\tau)|=c$.
The true map $p^*:V^\sigma\mapsto V$ is a placement, by Lemma~\ref{lem:count}.
A record both of whose branches lie in $\widehat\C_0$ is realized by every placement, both being pinned, so it adds the same amount to every score and plays no part in the comparison.

\begin{assumption}\label{ass:rigid}
Among all placements, $p^*$ is the only one realizing a maximal number of anchor records.
\end{assumption}

This is a rigidity condition on the framework whose nodes are the branches, whose pinned nodes are those of $\widehat\C_0$, and whose bars are the records the truth satisfies.
Bounding the cardinality of the image by $N$ is what makes the condition a reasonable one to impose, a map free to use more points having more parameters and being able to satisfy more records.
Maps with a smaller image are admitted and cost nothing, being more constrained rather than less, and admitting them is what makes the condition stable under perturbation of the crack.
The image is confined to $\overline\Omega$ because the crack is.

\begin{theorem}\label{thm:identif}
Let $\C$ be a polygonal crack in the convex polygon $\Omega$ satisfying Assumptions \ref{ass:collinear}, \ref{ass:separate}, \ref{ass:anchors}, \ref{ass:arcs} and \ref{ass:rigid}.
Then the graded arrival data $\{\mathcal D(x)\}_{x\in\partial\Omega}$ determines the vertex set $\mathcal V$.
\end{theorem}

\begin{proof}
By Lemma~\ref{lem:branches} the data determines the unordered family of pairs $f_{V^\sigma}=\dA(\cdot,V^\sigma)$, $\mu_{V^\sigma}=m(\cdot,V^\sigma)$, and with it each depth $\delta(V^\sigma)=\min\mu_{V^\sigma}$; by Lemma~\ref{lem:count} it determines $N$.

\medskip
\noindent\textbf{The branches of depth zero.}
Let $f$ be a branch with $\min\mu=0$, let $x$ realize that minimum and let $I$ be the regular arc containing $x$; the index is constant on $I$ by Lemma~\ref{lem:pwanalytic}, so the minimizer has no pivot there and $f=|\cdot-V|$ on all of $I$.
The set $F$ contains the corners of $\partial\Omega$, so $I$ lies inside one side and any three distinct $x_1,x_2,x_3\in I$ are collinear.
The three circles of centre $x_i$ and radius $f(x_i)$ meet in exactly two points, symmetric about the line $L$ carrying that side.
Since $L$ carries a side of the convex polygon $\Omega$ it is disjoint from $\Omega$, so the reflection of $V$ in $L$ lies in the open half-plane not containing $\Omega$; as $V\in\Omega$, exactly one of the two points lies in $\Omega$ and the other is discarded.
Hence $p^*$ is determined on $\widehat\C_0$, two branches at one vertex yielding the same point, and $\mathcal P$ is determined.

\medskip
\noindent\textbf{The records.}
For each ordered pair of branches the data decides whether their difference is constant on an arc with nonempty interior and whether the labels differ by one there, so $\mathcal R$ is determined.

\medskip
\noindent\textbf{Localization.}
The map $p^*$ is a placement, and by \eqref{eq:recordlen} it realizes every record arising from a pivot relation.
By Assumption~\ref{ass:rigid} no other placement realizes as many records, so $p^*$ is singled out among all placements and its image $\mathcal V$ is determined.
\end{proof}

\begin{remark}\label{rem:trilat}
A sufficient condition for Assumption~\ref{ass:rigid} is that the branches admit an ordering beginning with $\widehat\C_0$ in which each later one carries records to three earlier ones whose positions are not collinear; three circles with non-collinear centres meeting in at most one point, each branch is then located in turn.
That is the trilateration condition, and it was the hypothesis of an earlier version of this section.
It is too strong.
On a coiled crack every point of $\widehat\C$ of positive depth has a \emph{single} last pivot, the same one from every boundary point, because the geodesic to a vertex at the end of a corridor rounds the same corner wherever it starts; so a buried branch carries at most one record as a target, and no such ordering exists.
What saves the reconstruction is the unordered character of the records together with the bound on the image: a buried vertex is the last pivot of the branches deeper than itself, and the branches at vertices already placed have to be placed there and not at new points, because new points would make the image too large.
Section~\ref{sec:numerics} works this out on a two-turn spiral.
\end{remark}

\begin{corollary}\label{cor:uniqueness}
Two polygonal cracks in $\Omega$ satisfying the assumptions of Theorem~\ref{thm:identif} and producing the same graded arrival data have the same vertex set.
\end{corollary}

This is Theorem~\ref{thm:identif} read for two cracks at once, the vertex set being a function of the data alone.

To ask whether Assumption~\ref{ass:rigid} is generic one needs a space of cracks to be generic in.
Fix $N$, $c$ and the incidence structure, and for $v=(v_1,\dots,v_N)\in\Omega^N$ let $\C(v)$ be the crack with those vertices and that incidence.
Call a connected open $\Sigma\subset\Omega^N$ a \emph{stratum} if every $\C(v)$ with $v\in\Sigma$ satisfies Assumptions~\ref{ass:collinear}, \ref{ass:separate}, \ref{ass:anchors} and \ref{ass:arcs}, and if the following are independent of $v$ on $\Sigma$: the set $\widehat\C_{\mathrm d}$ together with the depths $\delta$, the set $\mathcal R$ of records, and, for each record, the pair of pivot chains that Lemma~\ref{lem:constancy} attaches to it.
On a stratum the positions of $\mathcal P$ and the record lengths are real-analytic functions of $v$, and the crack of Section~\ref{sec:numerics} lies in one.
A record whose constant is negative is realized by no map and we discard it, so every record below has $c>0$.

\begin{lemma}\label{lem:lengths}
Let $\Sigma$ be a stratum and $(\{V^\sigma,P^\tau\},c)$ a record.
Then on $\Sigma$
\begin{equation}\label{eq:chainsum}
c(v)=\sum_{\{a,a'\}\in A}|v_a-v_{a'}|-\sum_{\{b,b'\}\in B}|v_b-v_{b'}| ,
\end{equation}
where $A$ and $B$ are fixed sets of pairs of indices with $A\ne\varnothing$ and $A\cap B=\varnothing$, $A$ carried by a chain ending at $V$ and $B$ by a chain ending at $P$.
Moreover, for indices $i\ne j$ one has $c\equiv|v_i-v_j|$ on $\Sigma$ if and only if $A=\{\{i,j\}\}$ and $B=\varnothing$, and that happens exactly when the record comes from a pivot relation in which $P$ is the last pivot, so that $\{v_i,v_j\}=\{P,V\}$.
\end{lemma}

\begin{proof}
By Lemma~\ref{lem:constancy} the two minimizers share a first pivot $W$ on the arc carrying the record, and by Lemma~\ref{lem:pwanalytic} their pivot chains are constant there, so $c=\dA(W^\omega,V^\sigma)-\dA(W^\omega,P^\tau)$ with each term the length of a chain of segments between vertices.
Cancelling the pairs common to the two chains gives \eqref{eq:chainsum}, and $A\ne\varnothing$ because $c>0$.
In the first two alternatives of Corollary~\ref{cor:trichotomy} one has $W=P$ and $B=\varnothing$.

If $A=\{\{i,j\}\}$ and $B=\varnothing$ then $c=|v_i-v_j|$, and the chain from $P$ to $V$ is a single segment, which by Proposition~\ref{prop:lastpivot} is the last-pivot case.
Conversely let $c\equiv|v_i-v_j|$, let $E$ be the set of indices occurring in $A\cup B$, and suppose some $m\in E$ is neither $i$ nor $j$.
A chain visits each vertex at most once and no pair lies in both $A$ and $B$, so the pairs of $A\cup B$ containing $m$ can be written $\{m,w_1\},\dots,\{m,w_s\}$ with $s\ge1$ and the $w_t$ distinct; let $\epsilon_t$ be $+1$ or $-1$ according as the pair lies in $A$ or in $B$.
Since $\Sigma$ is open, $v_m$ may be moved freely, and
\[
0=\partial_{v_m}|v_i-v_j|=\partial_{v_m}c
=\sum_{t=1}^{s}\epsilon_t\,\frac{v_m-v_{w_t}}{|v_m-v_{w_t}|}
\qquad\text{on }\Sigma .
\]
Hold $v_m$ and all $v_{w_t}$ with $t\ge2$ fixed and move $v_{w_1}$: the term $t=1$ is a unit vector whose direction varies while the others do not, so the sum cannot vanish identically.
Hence $E\subset\{i,j\}$, so every pair of $A\cup B$ equals $\{i,j\}$, and since a chain contains it at most once and $A\cap B=\varnothing$ we get $A=\{\{i,j\}\}$ and $B=\varnothing$.
\end{proof}

\begin{corollary}\label{cor:pinned}
Let $\Sigma$ be a stratum.
There is a set $\mathcal N\subset\Sigma$, closed in $\Sigma$, with empty interior and zero Lebesgue measure, such that for every $v\in\Sigma\setminus\mathcal N$:
\begin{enumerate}
\item[(i)] $p^*$ realizes exactly the records coming from a pivot relation with $P$ the last pivot, so their number $\rho$ is the same for all such $v$;
\item[(ii)] of the records that a placement realizes with both branches sent into $\mathcal P$, every one is realized by $p^*$ between the same two points; their number is therefore at most the number $\rho_0$ of records $p^*$ realizes so;
\item[(iii)] hence a placement realizing at least as many records as $p^*$ realizes at least $r:=\rho-\rho_0$ records involving a branch sent outside $\mathcal P$.
\end{enumerate}
\end{corollary}

\begin{proof}
For each record and each pair $i\ne j$ the function $h=|v_i-v_j|-c$ is real-analytic on $\Sigma$, and by Lemma~\ref{lem:lengths} it vanishes identically only in the case described there.
Let $\mathcal N$ be the union of the zero sets of those $h$ that do not vanish identically; being a finite union of zero sets of nontrivial real-analytic functions on a connected open set it is closed in $\Sigma$, has empty interior and has measure zero.
Fix $v\in\Sigma\setminus\mathcal N$.
For (i), $p^*$ realizes $(\{V^\sigma,P^\tau\},c)$ exactly when $|V-P|=c$, which off $\mathcal N$ forces $c\equiv|V-P|$ and so, by Lemma~\ref{lem:lengths}, the last-pivot case; those records are realized by \eqref{eq:recordlen}.
For (ii), if $p$ realizes a record with $p(V^\sigma)=v_i$ and $p(P^\tau)=v_j$ in $\mathcal P$ then $|v_i-v_j|=c$ with $i\ne j$, so again $c\equiv|v_i-v_j|$ and $\{v_i,v_j\}=\{P,V\}$; in particular $P,V\in\mathcal P$ and $p^*$ realizes the record between those two points.
Part (iii) follows from (i) and (ii).
\end{proof}

The number $\rho_0$ is read off the data, being the number of records whose length is a distance between two points of $\mathcal P$.
The number $\rho$ is the number of records $p^*$ realizes; it is the largest number any placement realizes precisely when Assumption~\ref{ass:rigid} holds, so the enumeration that verifies the assumption computes it at the same time.
The next proposition says that the assumption, once verified at one crack, holds at all nearby ones.
Call an assignment \emph{true} if it sends every branch to the slot carrying its own vertex, and write $q^*(v)$ for the positions of the $k$ points of $\mathcal V\setminus\mathcal P$, so that the placements with a given assignment $\alpha$ are the maps $p_{\alpha,q}$, $q\in\overline\Omega^{\,k}$.

\begin{proposition}\label{prop:stable}
Let $\Sigma$ be a stratum and $v_0\in\Sigma\setminus\mathcal N$, and suppose that at $v_0$
\begin{enumerate}
\item[(a)] no placement other than $p^*$ realizes $\rho$ or more records, and
\item[(b)] the $r$ equations $|p^*(b)-p^*(b')|=c$ realized by $p^*$ and involving a branch outside $\mathcal P$ have, as functions of $q$ at $q=q^*(v_0)$, a Jacobian of rank $2k$.
\end{enumerate}
Then (a) and (b) hold at every $v\in\Sigma\setminus\mathcal N$ in some neighbourhood of $v_0$, and Assumption~\ref{ass:rigid} holds there.
\end{proposition}

\begin{proof}
By Corollary~\ref{cor:pinned}(i) the number of records realized by $p^*$ is $\rho$ at every point of $\Sigma\setminus\mathcal N$, so (a) is Assumption~\ref{ass:rigid}.
Condition (b) is the nonvanishing of the sum of the squares of the $2k\times2k$ minors of a matrix depending continuously on $v$, so it persists in a neighbourhood.

A placement is determined by its values on the set $\mathcal B:=\widehat\C_{\mathrm d}\setminus\widehat\C_0$ of branches that are not pinned, and we regard it as a point $q\in\overline\Omega^{\,\mathcal B}$ with $d(q,q')=\max_{b\in\mathcal B}|q(b)-q'(b)|$; the bound $\#p(\widehat\C_{\mathrm d})\le N$ says that $q(\mathcal B)$ has at most $k$ points outside $\mathcal P$.
Let $2\varepsilon_0$ be the least distance between two distinct points of $p^*(\widehat\C_{\mathrm d})$ at $v_0$.
For $v$ near $v_0$ and $d(q,q^*(v))<\varepsilon_0/2$, two branches separated by $p^*$ are separated by $q$, so the partition of $\widehat\C_{\mathrm d}$ into the fibres of $q$ refines the one induced by $p^*$; both have at most $N$ classes and that of $p^*$ has exactly $N$, so they agree, and such a placement is described by the positions of its $k$ classes outside $\mathcal P$, a point of $(\mathbb R^2)^k$ again written $q$.

\emph{Near $p^*$.}
We claim there are $\varepsilon\in(0,\varepsilon_0/2)$ and a neighbourhood $U_1$ of $v_0$ such that for $v\in U_1$ no placement with $0<d(q,q^*(v))\le\varepsilon$ realizes $\rho$ records.
The records outside the set $S^*$ realized by $p^*$ have positive residual at $(v_0,q^*(v_0))$ and there are finitely many of them, so after shrinking $\varepsilon$ and $U_1$ none of them is realized on that ball; a placement there realizing $\rho$ records therefore realizes a subset of $S^*$ of cardinality $\rho=\#S^*$, that is all of $S^*$, and in particular solves the $r$ equations of (b).
By (b) and the implicit function theorem those equations have $q^*(v)$ as their only solution on the ball, once $\varepsilon$ and $U_1$ are small enough, which proves the claim.

\emph{Away from $p^*$.}
Suppose (a) failed at points arbitrarily close to $v_0$: there would be $v_n\to v_0$ in $\Sigma\setminus\mathcal N$ and placements $p_n\ne p^*$ at $v_n$ realizing $\rho$ records or more.
By the claim, $d(q_n,q^*(v_n))>\varepsilon$ for $n$ large.
Passing to a subsequence, the set of records realized is a fixed $S$ with $\#S\ge\rho$ and $q_n\to q$ in the compact $\overline\Omega^{\,\mathcal B}$.
The record lengths are continuous on $\Sigma$, so $|q(b)-q(b')|=c(v_0)$ for every record of $S$, and $d(q,q^*(v_0))\ge\varepsilon$.
Moreover $q$ is a placement at $v_0$: each $q_n(\mathcal B)$ has at most $k$ points outside $\mathcal P(v_n)$, and in the limit points can merge but not separate.
So $q$ is a placement other than $p^*$ realizing $\rho$ records at $v_0$, contradicting (a).
Hence (a) holds on a neighbourhood of $v_0$, and with it Assumption~\ref{ass:rigid}.
\end{proof}

\begin{remark}\label{rem:count}
What separates Corollary~\ref{cor:pinned} from a proof that Assumption~\ref{ass:rigid} is generic is the following.
By (iii) a competing placement has to realize at least $r=\rho-\rho_0$ records involving one of the $k$ points outside $\mathcal P$, that is, to satisfy $r$ equations in the $2k$ coordinates of those points.
Each equation puts one point on one circle, so the system is over-determined as soon as $r>2k$, and a competitor would have to satisfy more equations than it has unknowns.
On the spiral of Section~\ref{sec:numerics}, $k=2$ and $r=6$.
What is not proved is that an over-determined system coming from a wrong assignment is inconsistent for $v$ outside a proper subset of the stratum: the equations are not in general position, their right-hand sides being the record lengths \eqref{eq:chainsum} of the same crack.
Proposition~\ref{prop:stable} is what we offer in its place, and Section~\ref{sec:numerics} verifies its hypotheses on a configuration, so the assumption holds on an open set of cracks and not at one only.
\end{remark}

\begin{remark}\label{rem:freeleg}
One constraint beyond the lengths is available and costs nothing.
If $(\{V,P\},c)$ comes from a pivot relation, then by (iii) of Proposition~\ref{prop:lastpivot} the final leg of the minimizer is the segment from $P$ to $V$, so that segment is an admissible trajectory and meets $\C$ at most at its endpoints.
Any part of $\C$ already determined therefore has to be free of it.
This is of no use in Theorem~\ref{thm:identif}, where the data is exact and the records are satisfied exactly, but it matters as soon as the lengths are only approximate: a reflected placement may satisfy the measured lengths to within the noise while putting a record segment across a segment of $\C$ already recovered, and the test removes it.
Section~\ref{sec:numerics} reports the difference.
The test is applied only to the records a candidate placement realizes, and only against segments recovered by Proposition~\ref{prop:edges}, so it uses no information the data has not already supplied.
\end{remark}

\subsection{The incidence structure}\label{sec:edges}

Theorem~\ref{thm:identif} recovers the vertices but not which pairs are joined.
That is in the data too, and it is here that the sector resolution of $\widehat\C$ earns its place.

\begin{remark}\label{rem:degree}
Under Assumption~\ref{ass:anchors} every point of $\widehat\C_{\mathrm{d}}$ contributes a branch, so the number of branches attached to a recovered vertex $V$ is the number of diffractive sectors at $V$.
If no sector at $V$ is exceptional this is the degree of $V$, and the degree sequence is read off before any further geometry.
\end{remark}

\begin{assumption}\label{ass:exposed}
For every $V^\sigma\in\widehat\C_{\mathrm{d}}$ and each of the segments bounding $\sigma$, there are boundary points $x$ with $m(x,V^\sigma)=0$ whose direction from $V$ tends, from inside $\sigma$, to the direction of that segment.
\end{assumption}

\begin{proposition}\label{prop:edges}
Under the hypotheses of Theorem~\ref{thm:identif} together with Assumption~\ref{ass:exposed}, and if every sector of $\C$ is diffractive, the data determines both segments of $\C$ incident to every junction of $\mathcal P$.
\end{proposition}

\begin{proof}
By Theorem~\ref{thm:identif} the vertices are known and each branch is attached to one of them, so for every $V^\sigma$ the set $A_0(V^\sigma)=\{x\in\partial\Omega:m(x,V^\sigma)=0\}$ is determined, being the part of that branch carrying the label $0$.
Since $\Omega$ is convex with $V\in\Omega$, the map $x\mapsto(x-V)/|x-V|$ is a homeomorphism onto its image, so
\[
\Theta(V^\sigma):=\Bigl\{\tfrac{x-V}{|x-V|}:x\in A_0(V^\sigma)\Bigr\}
\]
is determined as well.
A trajectory reaching $V$ inside $\sigma$ arrives along a direction of the closed arc $\overline\sigma$ of directions of $\sigma$, grazing along a bounding ray included, so $\Theta(V^\sigma)\subset\overline\sigma$.

Let $V$ be a junction of $\mathcal P$ and $\sigma,\sigma'$ its two sectors.
The directions of the two segments of $\C$ at $V$ cut $S^1$ into the two arcs $\sigma$ and $\sigma'$, so $\overline\sigma\cap\overline{\sigma'}$ is exactly that pair of directions and
\[
\overline{\Theta(V^\sigma)}\cap\overline{\Theta(V^{\sigma'})}\ \subset\ \overline\sigma\cap\overline{\sigma'} .
\]
By Assumption~\ref{ass:exposed} each of the two directions is a limit of $\Theta(V^\sigma)$ from inside $\sigma$ and a limit of $\Theta(V^{\sigma'})$ from inside $\sigma'$, so the inclusion is an equality.
The left-hand side is determined by the data, hence so is the pair of directions.
Finally the segment leaving $V$ in such a direction ends at a vertex on that ray, and that vertex is unique by Assumption~\ref{ass:collinear}, so the segment itself is determined.
\end{proof}

\begin{remark}\label{rem:tipsegment}
The argument needs two sectors and a tip has one.
The segment at a tip is nevertheless determined whenever its other endpoint is a junction of $\mathcal P$, being one of the two segments found there.
What the proposition leaves undetermined is a segment neither of whose endpoints is a junction of $\mathcal P$, each of them being a tip or a junction of positive visibility depth; the extreme case is a connected component of $\C$ made of a single segment with a tip at each end.
On the spiral of Section~\ref{sec:numerics} the segment $GH$ is of this kind, its two endpoints being the buried vertices.
Such segments are settled by the exhaustion of Lemma~\ref{lem:finite} along with the rest.
\end{remark}

\begin{remark}\label{rem:edgesdata}
The proof uses only the label-$0$ part of each branch, whereas Theorem~\ref{thm:identif} uses the deeper labels; the two statements make independent demands on the data.
The mechanism also differs from the one used in \cite{ChenXiongXu2026}, where the orientation and opening of a corner are recovered from diffraction coefficients, hence from calibrated amplitudes, and where the shadowed edge obtained in this way is a single one adjacent to a visible vertex.
Here the directions come from the geometry of the visibility arcs and no amplitude is used quantitatively.
\end{remark}

Proposition~\ref{prop:edges} falls short for a second reason as well.
Assumption~\ref{ass:exposed} asks the visibility arc of a sector to reach the directions bounding it, and on the spiral of Section~\ref{sec:numerics} it fails at two sectors: the arc of $F^0$ is cut short by a vertex standing in the way rather than by the segment $FG$, and $G$ and $H$ have no visible sector at all.
What closes the gap is that by then so little is left undetermined that it can be settled by exhaustion.

\begin{lemma}\label{lem:finite}
Under the hypotheses of Theorem~\ref{thm:identif} the data determines the degree of every vertex, and the set
\[
\mathfrak L:=\bigl\{\C'\ \text{a union of $c$ polygonal arcs with vertex set }\mathcal V
\ \text{and the same degrees}\bigr\}
\]
is finite and computable from the data.
\end{lemma}

\begin{proof}
By Theorem~\ref{thm:identif} every branch is attached to a recovered vertex, so the number of branches at $V$ is known; by Remark~\ref{rem:degree} and the hypothesis that no sector is exceptional it is the degree of $V$.
A member of $\mathfrak L$ is a partition of $\mathcal V$ into $c$ simple paths, of which there are fewer than $N!$, and the degree sequence and the requirement that the arcs be disjoint and non-self-intersecting are checked on each.
\end{proof}

\begin{assumption}\label{ass:separates}
No two members of $\mathfrak L$ produce the same graded arrival data.
\end{assumption}

\begin{theorem}\label{thm:crack}
Under the hypotheses of Theorem~\ref{thm:identif} together with Assumption~\ref{ass:separates}, the graded arrival data $\{\mathcal D(x)\}_{x\in\partial\Omega}$ determines the crack $\C$.
\end{theorem}

\begin{proof}
By Theorem~\ref{thm:identif} the vertex set is determined, and by Lemma~\ref{lem:finite} so is the finite set $\mathfrak L$, which contains $\C$.
The map sending a crack to its graded arrival data is injective on $\mathfrak L$ by Assumption~\ref{ass:separates}, and the data is observed, so $\C$ is its unique preimage.
\end{proof}

\begin{remark}\label{rem:checkable}
Assumption~\ref{ass:separates} is of a different kind from the others.
Assumptions~\ref{ass:collinear}, \ref{ass:separate}, \ref{ass:anchors} and \ref{ass:rigid} are conditions on the unknown crack and can only be argued to be generic; this one is a condition on a finite set that the data itself produces, so it can be \emph{checked} once the vertices are known, by comparing the candidates at finitely many boundary points.
Two candidates that agree at every point of a regular arc agree on it by analyticity, so finitely many points suffice to separate any two that differ at all, and the check terminates.
It is also cheap: a candidate is discarded by the first boundary point at which it fails, and on the spiral of Section~\ref{sec:numerics} the $720$ orderings with the right degrees reduce to $64$ that do not cross themselves, and those to one, in $73$ forward solves.
\end{remark}

\begin{remark}\label{rem:hullagain}
First arrivals cannot do this.
Two members of $\mathfrak L$ have the same vertex set, hence the same convex hull, so by Theorem~\ref{thm:blind} they agree in every first-arrival measurement whenever both satisfy Assumption~\ref{ass:pocketstanding}.
It is the graded arrivals, and only they, that separate them.
\end{remark}

\section{Numerical experiments}\label{sec:numerics}

Both configurations below are chosen to satisfy the standing assumptions, which the obvious configurations drawn on a grid do not: a right angle is one of the non-diffractive values \eqref{eq:nondiff}, so a crack whose junctions are right angles has a non-diffractive sector at every one of them, and a crack whose vertices have round coordinates tends to carry collinear triples and coincidences between the lengths of different chains, against Assumptions~\ref{ass:collinear} and \ref{ass:separate}.
Each configuration is therefore reported together with the margins by which it satisfies them.

All quantities are computed on the slit completion: a state of the shortest-path search is a point of $\widehat\C$, a pair of a vertex and the sector occupied on arrival, and a leg running along a crack segment carries the lip across it, the sectors adjacent to a segment at its two ends corresponding to the two sides of its line.
This is not a detail.
A search that records only the vertex, and admits any continuation whose direction shares a sector with the reversed arrival direction, lets a trajectory slide up one lip and step off on the other, which is crossing the crack at a junction; on the spiral of Section~\ref{sec:numspiral} such grazing legs reach $39\%$ of the junction states, and the resulting distances are too small by as much as $11.8$.
The solver was therefore checked against two configurations small enough to compute by hand, one exercising a slide that begins at a tip, where the two lips join and both sectors at the far end are reached at the same cost, the other a slide from one junction to another, where the lip has to be inherited; it reproduces the hand values exactly.

\subsection{Blindness of the first arrival}\label{sec:numblind}

Let $\Omega=(0,6)^2$, $x^*=(0.4,0.4)$ and
\[
\begin{gathered}
A=(1.1439,0.7439),\qquad B=(4.8525,1.1029),\qquad C=(5.5205,4.0113),\\
D=(1.2545,3.9372),\qquad E=(2.0062,1.8305),\qquad F=(3.9036,1.6986),
\end{gathered}
\]
with $\C_A$ the polygonal arc $A\!-\!B\!-\!C\!-\!D$ and $\C_B$ the arc $A\!-\!B\!-\!C\!-\!D\!-\!E\!-\!F$.
The vertices $E$ and $F$ lie strictly inside the convex hull of $\{A,B,C,D\}$, at distance at least $0.68$ from its boundary, so
\[
\operatorname{rch}_\Omega(\C_A)=\operatorname{rch}_\Omega(\C_B),
\]
of area $12.08$, and the added legs reach no free chord, which is Assumption~\ref{ass:pocketstanding}.
No three of the six vertices are collinear, the smallest sine of a triple being $0.106$, and every inner angle is at least $15\%$ away in relative terms from the nearest non-diffractive value $\pi/N$.

\begin{figure}[htbp]
\centering
\includegraphics[width=\textwidth]{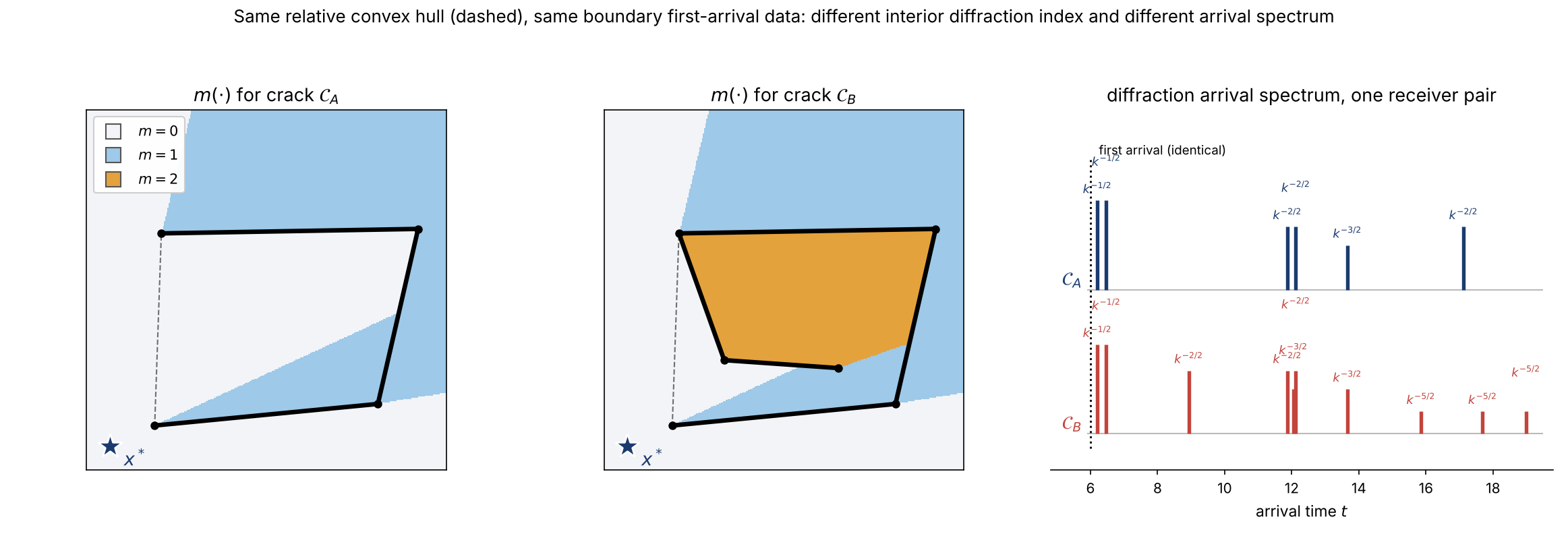}
\caption{Two cracks with the same relative convex hull, shown dashed. Left and centre: the diffraction index $m$ for $\C_A$ and for $\C_B$, from the source $x^*$. Right: the diffraction arrival spectrum at one receiver pair, each arrival labelled by its amplitude order $k^{-m/2}$. The first arrival, dotted, is the same for both cracks, as are all $496$ boundary first-arrival measurements.}
\label{fig:blind}
\end{figure}

\paragraph{Interior.}
The two relative convex hulls agree to the last digit, their area being $12.0804792841$ for both, while the diffraction index differs strongly, as Figure~\ref{fig:blind} shows:
\[
\bigl|\{m\ge2\}\bigr| = 0 \ \text{ for } \C_A,
\qquad
\bigl|\{m\ge2\}\bigr| = 7.856 \ \text{ for } \C_B,
\qquad |\Omega|=36 .
\]
No point of $\Omega$ needs more than one diffraction for $\C_A$, whereas for $\C_B$ a region of area a fifth of the domain needs two; the second value is stable to three digits as the grid is refined from $240^2$ to $721^2$.

\paragraph{Boundary.}
On $32$ boundary points, hence $496$ pairs,
\[
\max_{i,j}\bigl|L^{\C_A}_{ij}-L^{\C_B}_{ij}\bigr| = 0,
\qquad
m^{\C_A}_{ij}=m^{\C_B}_{ij}\ \text{ for every pair},
\]
and the Jacobian of the first-arrival data with respect to $(E_x,E_y,F_x,F_y)$ vanishes identically, its largest entry being $0$ in double precision.
This is Theorem~\ref{thm:blind} and Corollary~\ref{cor:derivative}.

\paragraph{Spectrum.}
The spectra differ at every receiver pair, as the count in Proposition~\ref{prop:notblind} says they must, and the computation confirms it pair by pair.
A single pair sees the three points $E^0,E^1,F^0$ of $\widehat\C$ hidden in the hull, so it supplies three equations for the four unknowns $(E_x,E_y,F_x,F_y)$ and the Jacobian has rank $3$; two pairs already give rank $4$, and six pairs give singular values
\[
12.68,\qquad 2.86,\qquad 1.91,\qquad 0.49,
\]
hence rank $4$ with condition number $25.8$.
What improves with the number of pairs is the conditioning rather than the rank: two pairs give condition number $175$, three give $158$, six give $25.8$.
The hidden vertices are therefore locally identifiable from the diffraction arrivals, and reasonably conditioned, in contrast with their exact invisibility in the first arrival.

\subsection{A spiral, and the reconstruction}\label{sec:numspiral}

The reconstruction is tested on a two-turn spiral $\C_E$ in $\Omega=(0,6)^2$, the arc through
\[
\begin{gathered}
A=(0.4408,0.2542),\quad B=(5.4245,0.9380),\quad C=(5.5409,5.5498),\\
D=(0.8290,5.0437),\quad E=(0.4138,1.2576),\quad F=(3.9068,1.5297),\\
G=(4.4547,4.0183),\quad H=(1.2051,4.1745),
\end{gathered}
\]
of diameter $7.352$, sampled at $960$ boundary points.
It was selected from random perturbations of a grid spiral by the standing assumptions themselves: the smallest sine of a vertex triple is $0.051$, no two arrivals coincide anywhere on $\partial\Omega$, and the six inner angles,
\[
0.551\pi,\quad 0.458\pi,\quad 0.569\pi,\quad 0.441\pi,\quad 0.594\pi,\quad 0.446\pi,
\]
are between $8\%$ and $19\%$ away in relative terms from $\pi/2$, the nearest non-diffractive value.
All fourteen points of $\widehat\C$ are therefore diffractive and visible, with visibility depths
\[
\begin{gathered}
\delta=0 \text{ at } A^0,B^0,B^1,C^1,D^1,E^1,F^0,\qquad
\delta=1 \text{ at } C^0,G^0,\\
\delta=2 \text{ at } D^0,H^0,\qquad
\delta=3 \text{ at } E^0,F^1,G^1 ,
\end{gathered}
\]
so $\mathcal P=\{A,\dots,F\}$ and the two vertices $G,H$ are buried.

\paragraph{The last pivot.}
Differences of two arrivals are exactly constant on $264$ arcs of eight samples or more.
On the $76$ of them along which $P$ is a pivot of the minimizer to $V^\varsigma$, the constant equals the length of the chain from $P$ onwards in all $76$ cases, which is \eqref{eq:constis} and with it the restriction Lemma~\ref{lem:restrict}; and conditions (i) and (ii) of Proposition~\ref{prop:lastpivot} agree on all $76$, in both directions.
Of the $23$ arcs on which $P$ is the last pivot, all $23$ satisfy (iii), and no arc satisfies (iii) without $P$ being the last pivot.
On the remaining $188$ arcs $P$ is not a pivot.
On $76$ of those it is $V$ that is a pivot of the minimizer to $P^\tau$, the alternative of Corollary~\ref{cor:trichotomy} that the label condition removes in Section~\ref{sec:branches}, and the label condition indeed fails on every one of the $76$.
It still holds on $17$ arcs, all of them among the $112$ on which neither vertex is a pivot of the other's chain, and none of those $17$ has $c=|P-V|$.
The two exceptions reported for the grid spiral of an earlier draft were the collinear triples it carried, and they disappear once Assumption~\ref{ass:collinear} holds.

\paragraph{The trilateration condition fails.}
Every point of $\widehat\C$ of positive depth has exactly one last pivot, the same from all $960$ samples:
\[
C^0,G^0\ \text{through}\ F^0,\qquad
D^0,H^0\ \text{through}\ G^0,\qquad
E^0,F^1,G^1\ \text{through}\ H^0 .
\]
A buried vertex therefore carries a single record as a target and the ordering of Remark~\ref{rem:trilat} does not exist, which is why Theorem~\ref{thm:identif} is stated over the anchor framework rather than layer by layer.
What places $G$ and $H$ is that each is also the last pivot of the points deeper than itself.

\paragraph{Exact data.}
The algorithm sees only the unordered data \eqref{eq:data} and never the crack: the branches are separated from the samples by the procedure of the last paragraph of this subsection, and everything below is computed from its output.
The six vertices of $\mathcal P$ are recovered by trilateration from the boundary to machine precision, the narrowest branches used being $B^1$ and $F^0$, which carry the label $0$ on $43$ and $45$ of the $960$ samples.
The data yields $37$ records on $23$ vertex pairs, of which $21$ carry the true distance and $16$ are spurious; no record is classified beforehand.
Fifteen of the $37$ join two branches that are already placed and are therefore realized by every placement; of the twenty-two that involve a branch still to be placed, seven carry the true distance.
$G$ and $H$ each inherit two records carrying the true distance to a vertex of $\mathcal P$, hence two circles apiece; those of $G$ meet in two points of $\Omega$ and those of $H$ in one, and the distance between $G$ and $H$, which the data supplies twice with the same value, picks out one of the two pairs:
\[
G=(4.454700,4.018300),\qquad H=(1.205100,4.174500),
\]
with errors $4.2\times10^{-10}$ and $2.6\times10^{-10}$, all eight vertices recovered.

\paragraph{The rigidity assumption, verified.}
Assumption~\ref{ass:rigid} can be checked outright on $\C_E$.
Seven of the fourteen branches carry the label $0$ on some arc and are placed directly, giving the six points of $\mathcal P$; by Lemma~\ref{lem:count} the image of a placement has $N=\frac12\cdot14+1=8$ points, so a placement uses two further points $X$ and $Y$, and the seven remaining branches go to one of the eight.
Of the records, twelve tie such a branch to a placed one and ten tie two of them; the true map realizes seven in all, six of which involve $X$ or $Y$, against the four coordinates of $X$ and $Y$.

The enumeration is finite.
A branch at $X$ realizing two records to placed points puts $X$ on two circles whose centres are placed and whose radii are measured lengths, and there are $4419$ such intersections inside $\Omega$.
Three numbers read off the data bound what a placement can reach.
Only one record has a length equal to a distance between two placed points, so at most one record is realized between two placed positions; no three records share a length, and all the records between $X$ and $Y$ impose the same distance, so at most two of them hold.
A placement reaching seven records therefore realizes at least four between a new point and a placed position, so at least two of them at one new point, and that point is among the $4419$.
The other is then either among them as well, or lies on one circle about a placed point and one about the first, or on no circle about a placed point at all, which would require four records at the first new point; the bound computed over the $4419$ candidates is three, so the last case is empty.
Both families were enumerated: $9\,761\,571$ pairs in the first and, in the second, every candidate against the $2\cdot126\cdot21$ circle pairs it generates.
An upper bound on the records a placement can realize, obtained by letting each branch choose its position independently and granting every record between two branches that any pair of the eight positions realizes, discards all but two pairs of the first family, and exactly one placement in all reaches seven records:
\[
X=(4.454700,4.018300),\qquad Y=(1.205100,4.174500),
\]
which is the truth to within $4.2\times10^{-10}$, the two orderings of the pair being the only duplicates found.
Assumption~\ref{ass:rigid} therefore holds on this configuration, and the map it selects also recovers the grouping, placing $G^0$ and $G^1$ at one point and $C^0,D^0,E^0,F^1$ at the four placed vertices they belong to.

\paragraph{The assumption on a neighbourhood.}
Proposition~\ref{prop:stable} turns that single verification into a statement about an open set of cracks once its condition (b) is checked.
The six equations the true map realizes that involve $X$ or $Y$ have, in the four coordinates of those two points, a Jacobian with singular values
\[
2.193,\qquad 1.205,\qquad 1.013,\qquad 0.844,
\]
hence rank four, so (b) holds, and $r=6$ exceeds $2k=4$ as Remark~\ref{rem:count} asks.
Assumption~\ref{ass:rigid} therefore holds at every crack of the stratum close enough to $\C_E$.

The proposition supplies no radius and we measured one.
Each vertex was moved by an independent random vector of length between $\tfrac12\varepsilon$ and $\varepsilon$ times the diameter; draws violating the standing assumptions were discarded; and for every survivor the data was recomputed from the perturbed crack and the trilateration of $\mathcal P$ and the enumeration repeated on it, with the assignment of the samples to the branches supplied as in Table~\ref{tab:noise}, since what is under test here is the rule that places the buried branches and not the separation.
The assumption was counted as holding when the only placements reaching the maximum were the true one and the same one with $X$ and $Y$ exchanged.
Table~\ref{tab:pert} reports what came out.
At $\varepsilon=0.01$ every perturbation stays in the stratum, the sector list, the depths and the record set being unchanged, and in each of them the true map is again the only one reaching the maximum.
At the two larger levels most perturbations leave the stratum, the visibility depths or the number of records having changed, so Proposition~\ref{prop:stable} says nothing about them, and the assumption held nonetheless in every one.
At $\varepsilon=0.10$, six of twelve finished inside the time allowed and all six held, the others producing more candidate points than the enumeration can pair.

\begin{table}[htbp]
\centering
\caption{Assumption~\ref{ass:rigid} under random perturbation of the vertices of $\C_E$, twelve per level, with the branch labels supplied. The columns are the number of perturbations whose combinatorial type is that of $\C_E$, so that Proposition~\ref{prop:stable} applies to them, the number in which the assumption holds, and the largest distance between the placement selected and the true one.}
\label{tab:pert}
\begin{tabular}{lccc}
\hline
$\varepsilon$ & in the stratum & assumption holds & largest error \\
\hline
$1\%$ & $12/12$ & $12/12$ & $3.5\times10^{-9}$ \\
$2\%$ & $7/12$  & $12/12$ & $4.4\times10^{-9}$ \\
$5\%$ & $1/12$  & $12/12$ & $3.8\times10^{-9}$ \\
\hline
\end{tabular}
\end{table}

\paragraph{The incidence structure.}
The branch counts give the degrees $1,2,2,2,2,2,2,1$, so $\C_E$ is a single path with endpoints $A$ and $H$.
Proposition~\ref{prop:edges} detects the segments bounding the sectors whose visibility arc reaches them, which here is $AB$, $BC$, $CD$, $DE$ and $EF$; the arc of $F^0$ ends at a vertex standing in the way rather than at the direction of $FG$, so that segment is not detected, and $G$ and $H$ have no visible sector.
Exhaustion settles the rest.
Of the $720$ orderings with the right degrees, $64$ do not cross themselves, and comparing their predicted arrivals with the observed ones at successive boundary points leaves exactly one,
\[
A\!-\!B\!-\!C\!-\!D\!-\!E\!-\!F\!-\!G\!-\!H,
\]
which is the crack.
The comparison cost $73$ forward solves in all: all but nine of the candidates are discarded by the first boundary point tried.
Assumption~\ref{ass:separates} therefore holds here, and it was checked and not assumed.

The combinatorial half of that count is certified rather than reported.
The vertices of $\C_E$ carry four decimals, so scaling by $10^4$ makes every coordinate an integer and every orientation test an exact integer determinant.
A short development accompanying the code proves in Lean, with no tolerance anywhere, that no three of the eight vertices are collinear, the sine at the first vertex of every one of the $56$ triples being at least $508/10000$, so that Assumption~\ref{ass:collinear} holds at $\C_E$ as a theorem and not as a numerical check.
This is what lets the enumeration test for proper crossings alone: the eight vertices are then distinct, two non-adjacent segments of the path share no endpoint, and with no three vertices collinear they can neither overlap nor meet without crossing.
On that basis the same development proves that the orderings with the right degrees number $720$, that exactly $64$ of them are free of self-crossings, that those $64$ are pairwise distinct and pinned at the two tips so that none is the reversal of another, and that the true ordering is among them.
The same development carries the arithmetic of Lemma~\ref{lem:count}, the incompatibility of labels that removes the second alternative of Corollary~\ref{cor:trichotomy}, the counting of Corollary~\ref{cor:pinned}, the case analysis above, the cardinalities behind Proposition~\ref{prop:notblind}, and the classification of the wholly non-diffractive junctions in Lemma~\ref{lem:onediffractive}.
It uses no library beyond the Lean core, and every decidable statement in it is reduced by the kernel rather than by compiled evaluation, so that nothing but the kernel is trusted.
The geometric statements are not in it, and the three bounds that the case analysis takes from the data are measured rather than certified, the record lengths being sums of square roots.

\paragraph{Noisy data.}
Each travel time is perturbed multiplicatively,
\[
t\ \longmapsto\ t\,(1+\sigma\varepsilon),\qquad \varepsilon\sim N(0,1)\ \text{independent},
\]
and the orders are kept exact, being integers read off the power of the frequency at which an arrival appears.
The level $\sigma=0.002$ is the one at which \cite{ChenXiongXu2026} report a tip error of about $3.3\%$.
The pipeline is the one the proof of Theorem~\ref{thm:identif} prescribes: the vertices of $\mathcal P$ are obtained by least squares from the samples carrying the label $0$, the records are the windows on which a difference of two arrivals is constant to within the noise, and the buried vertices are placed by the rule of Assumption~\ref{ass:rigid} together with Remark~\ref{rem:freeleg}.

One step of it is supplied rather than performed: Table~\ref{tab:noise} is computed with the assignment of the samples to the branches given, so that what it measures is the geometry alone.
Recovering that assignment from noisy data is a separate matter, treated in the next paragraph; run end to end, with the branches separated from the data as well, the reconstruction places all eight vertices in $6$ of the twelve realizations at $\sigma=0.0005$, in $2$ at $\sigma=0.001$ and in none above.

Given the separation, the reconstruction degrades linearly in $\sigma$ and the errors, as fractions of the diameter $7.352$, are those of Table~\ref{tab:noise}.
At $\sigma=0.002$ every one of the twelve realizations places all eight vertices, the worst error over the six vertices of $\mathcal P$ being $0.59\%$ of the diameter and the median error at the buried vertices $0.08\%$.
The comparison with the $3.3\%$ of \cite{ChenXiongXu2026} is not like for like: their reconstruction starts from scattered fields and ours from arrival times already extracted and labelled, so the figures measure different things and only the order of magnitude is meaningful.
What the table does show is that the geometry of Section~\ref{sec:spectrum} is not the fragile part.
At $\sigma=0.005$ the selection of a placement starts to fail, a reflected position satisfying the measured lengths to within the noise; without the free-chord test of Remark~\ref{rem:freeleg} that already happens at $\sigma=0.002$.

\begin{table}[htbp]
\centering
\caption{Reconstruction of $\C_E$ from perturbed arrivals, twelve realizations per level, errors as percentages of the diameter. The branch labels are supplied, so that the table measures the geometry and not the separation of the branches. The columns are the largest error over the six vertices of $\mathcal P$, the median over the twenty-four buried-vertex errors, the largest of them, and the number of realizations placing both buried vertices to within $0.7\%$ of the diameter.}
\label{tab:noise}
\begin{tabular}{lcccc}
\hline
$\sigma$ & $\mathcal P$, worst & buried, median & buried, worst & placed \\
\hline
$0.05\%$ & $0.15$ & $0.021$ & $0.12$ & $12/12$ \\
$0.1\%$  & $0.30$ & $0.042$ & $0.25$ & $12/12$ \\
$0.2\%$  & $0.59$ & $0.083$ & $0.49$ & $12/12$ \\
$0.5\%$  & $1.48$ & $0.61$  & $57.4$ & $6/12$ \\
\hline
\end{tabular}
\end{table}

\paragraph{Separating the branches is the fragile step.}
The data at each sample is an unordered set, so the branches have to be recovered before anything else, and that is where Assumption~\ref{ass:separate} does its work.
Sorting the arrivals at each sample costs nothing and gives continuous functions that follow the branches except where two of them meet; on $\C_E$ there are $36$ such meetings along $\partial\Omega$.
At a meeting the orders decide when they differ, being exact integers, and otherwise the two slots are extrapolated from one side and the two possible continuations are compared on the other, which is the numerical form of the analytic continuation Assumption~\ref{ass:separate} provides.
Since $\partial\Omega$ is closed, composing the decisions once around must return the identity, and that check repairs an isolated wrong decision.
On exact data the procedure recovers the branches at $97.9\%$ of the samples and at $99.7\%$ of the branch--sample pairs, and the records read off that output are the ones used above, the samples it misplaces being too few to disturb a window of constancy.
At $\sigma=0.0005$, averaged over twelve realizations, the figures are $94.6\%$ and $99.2\%$; at $\sigma=0.001$ they drop to $75\%$ and $96\%$ with a wide spread between realizations, and a single wrong decision at a meeting exchanges two branches for the rest of the boundary and spoils the reconstruction downstream.
This is a limitation of the procedure and not of the data: two branches that meet transversally are distinct analytic functions, and what fails is the numerical continuation across a meeting whose neighbourhood carries noise of the order of the sample spacing.
Separating the branches robustly is a problem of its own and we do not solve it here, but one remark narrows it.
A meeting is an accident of the receiver.
Holding a receiver at $y$ rather than letting it tend to the source adds to each branch the constant $\dA(y,V^\sigma)$, so a pair that meets at $x$ for one receiver meets, for another, where their difference equals the difference of those two constants, which is elsewhere.
A few receivers therefore leave no point of $\partial\Omega$ at which a given pair is ambiguous in all of them, and the decision at a meeting in one record is in principle read off another in which the same two branches are apart.
What this needs first is a match between the branches of different records, and that match is the same difficulty once removed; we have not found a formulation that beats the single record, and record the observation because it says where the obstruction is not.

\paragraph{A misread order.}
Everything perturbed above is a length.
The integer index is perturbed by nothing, and it carries more weight than any length: it decides the arcs on which a branch is trilaterated, it forms a record through the condition $m_a=m_b+1$ of Definition~\ref{def:records}, and in the separation just described it is what settles a meeting when the two orders differ.
We therefore raised the index of one branch by one, in turn for each of the fourteen, on a single sample, on a tenth of the boundary and on every sample, and re-ran the chain: forty-two perturbations.
A single misread sample is absorbed in all fourteen cases, the record set, the candidate count and the placement coming out unchanged.
On a tenth of the boundary four are absorbed and ten change the bookkeeping the method computes for itself, the number of records or the number of candidate points or both.
Raised on every sample all fourteen announce themselves: nine leave the candidate enumeration unable to finish in sixty seconds, against about eight unperturbed, and five change the record counts.
Of the forty-two perturbations thirty-three left an enumeration that terminated, and every one of those recovered the true pair to $4\times10^{-10}$; in the five systematic ones it was moreover the only pair reaching the record count, the perturbation having broken the exchange of the two buried vertices that the exact data leaves open.
No perturbation returned a different crack.
A misread order is therefore expensive and not dangerous: what it costs is the reconstruction, not its correctness, and the failure announces itself as a refusal rather than as a confident wrong answer.

\subsection{The data model, against a wave computation}\label{sec:numwave}

The data \eqref{eq:data} postulates that each arrival can be given an integer, the order at which it appears in the frequency, and the grading \eqref{eq:order} is what licenses that.
The grading is a theorem about an asymptotic expansion, not a statement about any particular computation, so it is worth seeing the integers come out of one.
We therefore solve a scattering problem for a crack, read the arrivals off the computed field, and compare their orders with \eqref{eq:order}.

The crack is modelled as a sound-soft open arc: the total field vanishes on it, which blocks it exactly as the admissible-path model does and carries the same diffraction orders, the diffraction coefficient but not the power of $k$ depending on the boundary condition.
With the single-layer representation the condition becomes a first-kind integral equation with a logarithmic kernel, and the density blows up like the inverse square root of the distance to a tip.
For a straight slit the arc is smooth and the classical substitution $s=\cos t$ absorbs that blow-up, after which the Martensen--Kussmaul rule for the periodic logarithm and the trapezoidal rule for the analytic remainder converge geometrically; a few points per wavelength give twelve digits.
For an arc with a corner no such substitution is available and we fall back on a graded panel mesh, which is accurate to about a per cent.

Given the field $u(k)$ at a receiver over a band of wavenumbers, the arrivals are separated by fitting
\begin{equation}\label{eq:fitmodel}
u(k)\ \approx\ \sum_j c_j\,k^{-p_j}\,e^{\mathrm i k t_j},
\end{equation}
the times $t_j$ being the lengths of the admissible geodesics, the coefficients $c_j\in\mathbb C$ and the orders $p_j$ free.
Separating the arrivals by their phases rather than by windowing in time is what makes a weak arrival readable beside a strong one at a nearby time.
In the plane geometrical optics predicts
\[
p_j=\tfrac12(1+m_j),
\]
one half from the point source and one half for each diffraction, so that the \emph{differences} between the $p_j$ are the grading $k^{-m/2}$ of \eqref{eq:order}.

\paragraph{A slit, hard and soft.}
Let the slit run from $A=(-1,0)$ to $B=(1,0)$, the source be at $(-0.2,-1)$ and the receiver at $(0.5,0.9)$, so that the straight path between them is blocked.
The geodesics round one tip, round the other, or reach the far tip along the slit and diffract there:
\[
2.5916\ (m=1),\qquad 3.0299\ (m=1),\qquad 4.3102\ (m=2),\qquad 5.3113\ (m=2),
\]
the last two with their middle leg along the slit, which is the grazing case of Remark~\ref{rem:grazing}.
On the sound-hard crack the fit \eqref{eq:fitmodel} over $k\in[80,200]$ has a relative residual of $1.6\times10^{-3}$ and gives
\[
\begin{gathered}
p=0.999\pm0.000,\qquad p=1.001\pm0.000, \\
p=1.500\pm0.009,\qquad p=1.501\pm0.016,
\end{gathered}
\]
against the predicted $1$, $1$, $\tfrac32$, $\tfrac32$: every order to three decimals, the grazing arrivals included.
That is \eqref{eq:order} measured, with the integer $m$ coming out of a computation rather than an expansion.

\begin{figure}[htbp]
\centering
\includegraphics[width=\textwidth]{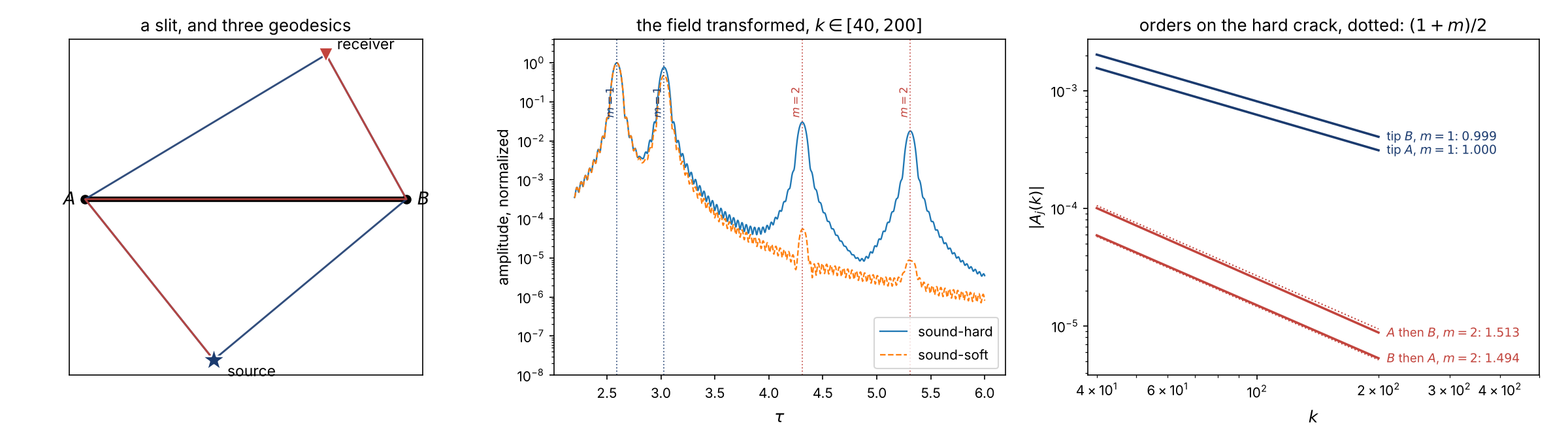}
\caption{Left: a slit, with the two singly diffracted geodesics and one of the two whose middle leg runs along the slit. Centre: the computed field transformed to the conjugate variable, for a sound-hard and a sound-soft crack, normalized; the two arrivals at $m=2$ are present in the first and absent in the second. Right: the fitted amplitudes on the hard crack against the orders $(1+m)/2$ predicted by \eqref{eq:order}, dotted; the panel shows the whole computed band $k\in[40,200]$, while the orders quoted in the text are those of the fit over $[80,200]$.}
\label{fig:grading}
\end{figure}

On the sound-soft crack the same two singly diffracted arrivals come out with the same orders, but the grazing ones do not survive.
Normalizing the transform of the field by its largest peak, the four arrivals stand at
\[
1,\qquad 0.768,\qquad 3.0\times10^{-2},\qquad 1.8\times10^{-2}
\]
on the hard crack and at
\[
1,\qquad 0.480,\qquad 5.5\times10^{-5},\qquad 8.8\times10^{-6}
\]
on the soft one, where the level of a window containing no arrival is $3.5\times10^{-5}$ and $1.7\times10^{-6}$ respectively.
The grazing arrivals are thus plainly present in the first case and at or below the floor in the second, weaker there by factors of $550$ and $2000$.
Figure~\ref{fig:grading} shows both.

Two things this computation does not do.
It works with one straight crack, because that is where a spectrally accurate solver is available: the substitution absorbs the density exactly and the orders come out to three decimals.
A crack with a junction needs a different discretisation, the density there being singular in another way, and the graded panel mesh we fall back on is accurate to a few per cent only, which is not enough to read an order; the orders at a junction are therefore not measured here.
Nothing in \cite{MelroseWunsch, FordWunsch} distinguishes a junction from a tip, each cone point costing the same number of derivatives whatever its angle, so we expect no new feature there, but we have not checked it.
Second, the geodesic lengths are given to the fit rather than found by it, so what is verified is the grading and not an inversion: a reconstruction from measured fields would have to find the arrivals and their orders together.

\section{Conclusion}\label{sec:conclusion}

The obstruction to reconstructing a crack from boundary geodesic lengths is sharper than a failure of uniqueness, and it is specific to the first arrival.
Under a dead-end condition on the relative convex hull, the minimizing trajectory between two boundary points is itself determined by that hull, so that every functional of it is blind to whatever the hull hides: the arrival time, the number of pivots, the sliding set, the curvature accumulated along it, and therefore the leading amplitude of geometrical optics.
The boundary data is moreover stationary in the directions that move the hidden part, so no regularization recovers it.
Measuring energy rather than time buys nothing as long as only the first arrival is read.

The later arrivals do see what the first one hides.
Every tip and junction radiates as a secondary source in the sense of Huygens, and the spectrum of arrivals they produce determines the vertex set of a polygonal crack, constructively and under explicit genericity hypotheses, however deep a vertex is buried.
The reconstruction is not a peeling in the visibility depth: on a coiled crack a buried vertex is the target of a single record, and what places it is that it is also the last pivot of the points deeper than itself.
The right object is therefore the framework whose bars are the measured records, pinned at the vertices seen directly from the boundary, and the hypothesis is its rigidity.
The engine is the identity $\dA(x,V)=\dA(x,P)+|P-V|$ at the last pivot, in which both terms on the right are themselves measured arrivals, together with Proposition~\ref{prop:lastpivot}, which recognizes the last pivot by a drop of exactly one in the pivot count and so makes the identity usable from the data alone.

Two questions are left open.
The hypotheses under which the reconstruction is proved are of three kinds.
Assumptions~\ref{ass:collinear} and \ref{ass:separate} are generic, their failure confining the vertex positions to a closed set of positive codimension, although that set is not described.
Assumption~\ref{ass:anchors} is no condition at all in the class of Assumption~\ref{ass:arcs}, by Remark~\ref{rem:anchorsfree}.
Assumption~\ref{ass:exposed} is neither generic nor vacuous: it fails on an open set of cracks, the spiral of Section~\ref{sec:numerics} among them, which is why Theorem~\ref{thm:crack} is carried by the exhaustion of Lemma~\ref{lem:finite} and not by Proposition~\ref{prop:edges}.
The rigidity of the framework of branches, Assumption~\ref{ass:rigid}, stands differently.
Corollary~\ref{cor:pinned} removes from it everything happening at the vertices already placed, leaving an over-determined system of circle conditions on the coordinates of the buried ones, and Proposition~\ref{prop:stable} makes a verification at one crack a statement about a neighbourhood of it.
What is missing is that such a system, when it comes from a wrong assignment of the branches, is inconsistent for generic vertex positions; a proof, or a crack designed to violate it, would settle the matter.
Second, the identifiability statements are not accompanied by a stability estimate.
Section~\ref{sec:numerics} reports what noise does in practice, and the behaviour is not uniform across the steps: trilateration and the measurement of a record both average over hundreds of samples and degrade linearly in the noise, whereas the separation of the arrival branches is a discrete decision that is correct almost everywhere and wrong near a crossing, and the selection of a placement among the candidates is a discrete decision too.
The integer orders are a third discrete input, and the one the other two consume; Section~\ref{sec:numerics} reports what a misread order does, which is to stop the reconstruction rather than to move it.
A stability estimate would have to treat the continuous and the discrete parts separately, and it is the second that decides when the method stops working.

The amplitudes entered the data only as integer labels, through the grading \eqref{eq:order}, and Section~\ref{sec:numwave} checks that those integers can be read off a wave computation rather than only off an asymptotic expansion.
What it does not do is close the gap between the two settings: the crack there is sound-hard, as Remark~\ref{rem:grazing} requires, and the orders are extracted with the geodesic lengths known in advance, whereas an inversion from measured fields would have to find the arrivals and their orders at once.
Carrying out the matched asymptotics for the slit completion, and with it the passage from a measured field to the data \eqref{eq:data}, would place the present geometric statements inside a genuine diffraction theory rather than beside one.

\section*{Acknowledgements}
We acknowledge Ho Chi Minh City University of Technology (HCMUT), VNU-HCM for supporting this study.

\bibliographystyle{unsrt}
\bibliography{references}

\end{document}